\PassOptionsToPackage{sort&compress}{natbib}
\documentclass[final,3p,11pt,numbers,nopreprintline]{elsarticle}
\ifdefined\pdfgentounicode
  \ifnum\pdfgentounicode=0
    \input{glyphtounicode.tex}
  \fi
\fi
\usepackage[T1]{fontenc}
\usepackage[utf8]{inputenc}
\usepackage{lmodern}
\usepackage{amsmath,amssymb,amsthm,mathtools}
\usepackage{microtype,booktabs,longtable,array,enumitem}
\usepackage{xcolor}
\usepackage{pgfplots}
\pgfkeysifdefined{/pgfplots/compat/labels/1.18/.@cmd}
  {\pgfplotsset{compat=1.18}}
  {\pgfplotsset{compat=1.17}}
\definecolor{ink}{HTML}{233F4D}
\definecolor{curve}{HTML}{CB6848}
\usepackage{hyperref}
\hypersetup{pdfauthor={Chong Lai},colorlinks=true,linkcolor=blue!45!black,citecolor=blue!45!black,urlcolor=blue!45!black,pdftitle={Simple wave-breaking criteria for a generalized Degasperis-Procesi equation}}
\newtheorem{theorem}{Theorem}[section]

\newtheorem{lemma}{Lemma}
\newtheorem{corollary}[theorem]{Corollary}
\theoremstyle{remark}
\newtheorem{remark}[theorem]{Remark}
\newcommand{\R}{\mathbb R}
\newcommand{\norm}[1]{\left\lVert#1\right\rVert}
\newcommand{\abs}[1]{\left|#1\right|}
\newcommand{\dd}{\,\mathrm d}
\newcommand{\E}{\mathcal E}
\newcommand{\T}{T_*}
\DeclareMathOperator{\sgn}{sgn}
\numberwithin{equation}{section}
\setlist{itemsep=3pt,topsep=5pt}
\begin{document}
\begin{frontmatter}
\title{Simple wave-breaking criteria\\for a generalized Degasperis-Procesi equation}
\author{Chong Lai\corref{cor1}}
\ead{laichong@cdut.edu.cn}
\address{Business School, Chengdu University of Technology\\
No.~1 Erxianqiao East 3rd Road, Chengdu, Sichuan 610059, China}
\cortext[cor1]{Corresponding author.}
\begin{abstract}
The Cauchy problem
$u_t-u_{txx}+muu_x=3u_xu_{xx}+uu_{xxx}$ on $\R$, with constant $m>0$ and initial data in $H^s(\R)$ ($s>3/2$), is investigated. A characteristic framework yields five sufficient wave-breaking criteria with explicit lifespan bounds. A sharpened amplitude estimate gives a slope-amplitude threshold for every $m>0$. For $1\le m\le4$, we establish the single-point wave breaking condition $u_0'(x_0)<-\beta_0(m)\abs{u_0(x_0)}$, where $\beta_0(m)\in[0,1]$ is defined by $m-1=4\beta_0^2(1+2\beta_0)/(1+3\beta_0)$; this condition involves no global norm. When $m=4$, the single-point criterion is $u_0'(x_0)<-\abs{u_0(x_0)}$, which is a complete answer to the open problem raised in Xiao et al.~\cite{XZL24}.  For $m>4$, a mixed pointwise-value and amplitude criterion lowers the amplitude threshold near zeros of the initial profile. For odd data and every $m>1$, positivity of the nonlocal forcing yields a quantitative criterion allowing zero or sufficiently small positive slope. The five sufficient hypotheses and the pointwise versions of their lifespan bounds involve only the parameter $m$, the initial values $u_0(x_0)$ and $u_0'(x_0)$, the amplitude $\norm{u_0}_{L^\infty}$ and, for the odd-data forcing criterion, the convolution value $(p*u_0^2)(x_0)$, together with the stated symmetry assumptions.
\end{abstract}
\end{frontmatter}
\thispagestyle{plain}

\section{Introduction}
Wave breaking is a finite-time singularity in which a solution remains bounded while its spatial slope becomes unbounded. For shallow-water equations, a useful breaking theorem usually provides checkable conditions on the initial profile that imply slope divergence. The Camassa-Holm (CH) and Degasperis-Procesi (DP) equations provide central examples. Their integrable structures were established in the foundational works of Camassa and Holm \cite{CH93} and Degasperis et al .\cite{DHH02}; their hydrodynamical interpretation was developed by Constantin and Lannes \cite{CL09}.

We consider the real-line Cauchy problem
\begin{equation}\label{eq:pde}
\begin{cases}
u_t-u_{txx}+muu_x=3u_xu_{xx}+uu_{xxx},&t>0,\ x\in\R,\\
u(0,x)=u_0(x),&x\in\R,
\end{cases}
\end{equation}
where $m>0$ is constant, $u_0\in H^s(\R)$ with $s>3/2$ and $\norm{u_0}_{L^\infty}>0$. The first equation in problem (\ref{eq:pde}) is a specialization of the generalized DP equation studied in \cite{Chenjing}; the hydrodynamical background of CH and DP is discussed in \cite{CL09}. When $m=4$, it is the classical DP equation. When $m=1$, it reduces, in its nonlocal formulation, to inviscid Burgers. The first equation in problem (\ref{eq:pde}) does not contain the classical CH equation: the coefficient of $u_xu_{xx}$ in the DP model is $3$, whereas the coefficient of $u_xu_{xx}$ in the CH equation equals $2$. 

The classical breaking theory for CH was developed through continuation arguments, slope estimates and initial-data conditions by Constantin and Escher \cite{CE98,CErate00} and Li and Olver \cite{LO00}. McKean \cite{M04} gave a breakdown characterization by using the momentum structure. Such a global structural characterization is stronger in a different direction than a sufficient pointwise criterion: a pointwise criterion is convenient to verify, but does not classify all global solutions. The corresponding DP theory includes the Cauchy-problem analysis in Yin \cite{Y03}, sufficient blow-up conditions in Zhou \cite{Z04}, global-versus-breaking results in Liu and Yin \cite{LY06}, and the blow-up structure and weak-solution results of Escher et al.~\cite{ELY06,ELY07}. These investigations already establish slope divergence. Holm and Staley \cite{HS03} analyze the convection-stretching balance in the standard $b$-family, providing useful context for the model distinction discussed above. Coclite et al.~\cite{CHK05} establish global weak solutions for a generalized hyperelastic-rod equation. Dissipative DP is studied by Wu and Yin \cite{WY08} and Escher et al.~\cite{ELW25}; the latter authors also investigate Coriolis effects \cite{ELW26}. Recent CH work also sharpens the distinction between models and hypotheses. Han and Yang \cite{HY25} use coupled Riccati inequalities for extremal slopes and derive lifespan and breaking-rate estimates. Fu and Wang \cite{FW23} include dissipation and higher nonlinearities. Novruzov and Bayrak \cite{NB22}, and Guo and Zhou \cite{GZ26} treat coupled dispersive systems, while Zhou and Lai \cite{ZL24} obtain single-point conditions for a generalized rod equation. Wang and Guo \cite{WG23} investigate persistence and blow-up for a generalized CH equation written in a velocity-potential variable. 

Related threshold mechanisms in nonlocal balance laws and coupled shallow-water systems place the present estimates in a broader analytical setting. Liu and Tadmor \cite{LT01} study a convolution balance law in which convection and nonlocal forcing compete. They obtain sufficient thresholds for finite-time breakdown and global smooth evolution, with the initial slope and velocity variation entering the comparison. Their analysis illustrates why an amplitude estimate must be coupled to a slope inequality. In the present equation, however, the forcing is the derivative of a convolution of $u^2$, and the constants must be derived from that quadratic structure.

Characteristic methods also play a central role in related nonlocal dispersive models. Chen et al.~\cite{CLQZ15} establish oscillation-induced blow-up for the modified CH equation with linear dispersion by deriving Burgers-type inequalities along characteristics and tracking the interaction between the solution and its gradient. Hur \cite{H17} proves wave breaking for the Whitham equation under suitable regularity and steepness assumptions on the initial data, including a sufficiently negative initial slope. These results illustrate how characteristic estimates can detect singularity formation in different shallow-water models. For \eqref{eq:pde}, the quadratic convolution structure allows us to derive explicit slope-amplitude thresholds and, in a suitable parameter range, a condition involving only the initial value and slope at one point.

For coupled models, Fan et al.~\cite{FGL16} derive a rotation-two-component CH system for equatorial water waves and investigate how Coriolis effects and nonlocal nonlinearities influence wave breaking. Their analysis combines characteristics, conserved quantities and Riccati-type differential inequalities. Chen et al.~\cite{CFGL17} analyze wave breaking and solitary waves for a rotation-two-component CH system. Their use of local dynamical structure to obtain sufficient breaking conditions provides a related perspective on characteristic estimates. Our scalar generalized DP equation has neither the second component nor the Coriolis terms of that system. Here a one-sided convolution estimate and, for odd profiles, a stationary central characteristic yield explicit parameter-dependent conditions. These connections concern the method of estimating nonlinear steepening.

Local-in-space criteria remove global initial norms from the sufficient hypothesis. Brandolese \cite{B14} proved, in particular, that $u_0'(x_0)<-\abs{u_0(x_0)}$ forces CH model breakdown. Brandolese and Cortez \cite{BC14,BCrod} developed related criteria and convolution estimates for broader dispersive and rod equations. For periodic DP, Brandolese \cite{BL16} obtained a pointwise criterion and a Liouville theorem. More recent generalized-DP studies include Deng \cite{D22}, Xiao et al.~\cite{XZL24}, and Li et al.~\cite{LML26}. The latter two works already report conservation laws, bounds for the solution amplitude, and breaking criteria on both the line and circle under coefficient restrictions. Thus conservation-based amplitude control and local breaking criteria for DP-containing equations have direct antecedents. These works motivate a precise distinction between the equation, the spatial domain, the parameter range, and the data used by a sufficient wave breaking criterion. In the present work, for problem (\ref{eq:pde}),  we establish a norm-free, single-point condition of wave breaking throughout $1\le m\le4$. From our obtained criterion, we derive that the local-in-space wave-breaking criterion for the DP equation on the line reads
\[
u_0'(x_0)<-\abs{u_0(x_0)},
\]
which supplies a norm-free sufficient condition for real-line DP and fully answers the open problem posed in Xiao et al .\cite{XZL24}. Zhao and Yan \cite{ZY25} prove wave breaking for classical DP on the line without using conservation laws, using a conservation-free amplitude estimate; Section~6 compares \eqref{eq:envelope} with the elementary weaker-envelope benchmark. The present paper uses a quadratic invariant to justify the bounded-amplitude conclusion on arbitrary finite intervals.  

 More specifically, the contributions of the present work are as follows.  We obtain five sufficient wave-breaking criteria with explicit lifespan bounds. A sharpened amplitude estimate gives a slope-amplitude threshold for every $m>0$. For $1\le m\le4$, we establish the single-point wave breaking condition $u_0'(x_0)<-\beta_0(m)\abs{u_0(x_0)}$, with $0\leq\beta_0(m)\leq 1$ defined in Section~4, which involves no global norm and implies wave breaking for \eqref{eq:pde}. For $m>4$, a mixed pointwise-value and amplitude criterion lowers the amplitude threshold near zeros of the initial profile; we identify its exact range of advantage. For odd data and every $m>1$, positivity of the nonlocal forcing yields a quantitative criterion allowing zero or sufficiently small positive slope. A known positive quadratic invariant, equivalent to the squared $L^2$ norm, bounds the amplitude on finite time intervals and identifies finite-lifespan breakdown with negative slope divergence. Explicit comparisons separate these quantitative refinements from established conservation and odd-symmetry mechanisms.

To describe our results, let
\[ p(x)=\tfrac12e^{-|x|},\qquad
P=p*u^2.
\]
The first equation in problem \eqref{eq:pde} becomes
\begin{eqnarray}\label{eq:nonlocal}
u_t+uu_x=-\frac{m-1}{2}P_x,
\end{eqnarray}
which leads to
\begin{eqnarray}\notag
u_{tx}+uu_{xx}=-u_x^2+\frac{m-1}{2}u^2-\frac{m-1}{2}P.
\end{eqnarray}
The characteristic slope contains the competing terms $-u_x^2$, $\frac{m-1}{2}u^2$, and $-\frac{m-1}{2}P$.

Section~2 gives the characteristic identities and continuation mechanism. Sections~3--5 prove the five wave breaking criteria. Section~6 compares the thresholds and specific published results, and gives smooth examples. Section~7 states the conclusions.

\section{Preliminaries and the wave-breaking mechanism}
\subsection{Local strong solutions and characteristic identities}
We use the local well-posedness lemmas for generalized DP equations in
\cite{Chenjing} and invoke the local theory without reproducing its proof.

\begin{lemma}[Short-time existence; {\cite[Theorem 3.6]{Chenjing}}]\label{lem:local}
Let $m>0$, $s>3/2$, and $u_0\in H^s(\R)$. There is a time $T>0$, depending only on $s$, $m$, and $\norm{u_0}_{H^s}$, for which \eqref{eq:pde} has a unique strong solution. The solution has a maximal lifespan $\T\in(0,\infty]$ and satisfies
\begin{equation}\label{eq:regularity}
u\in C([0,\T);H^s(\R))\cap C^1([0,\T);H^{s-1}(\R)).
\end{equation}
On a common short interval, the solution depends continuously on $u_0$ in these spaces. Moreover,
\[ \frac{\mathrm d}{\mathrm dt}\norm{u(t)}_{H^s}
\le C_{s,m}\bigl(\norm{u(t)}_\infty+\norm{u_x(t)}_\infty\bigr)\norm{u(t)}_{H^s}
\]
in the integrated sense. In particular, if $\T<\infty$, then
\begin{equation}\label{eq:localcontinuation}
\int_0^{\T}\bigl(\norm{u(t)}_\infty+\norm{u_x(t)}_\infty\bigr)\dd t=\infty.
\end{equation}
\end{lemma}

The continuation estimate follows from the Sobolev transport estimate
for \eqref{eq:nonlocal} and the tame bound
\[
\norm{\partial_x(p*u^2)}_{H^s}
\le C_s\norm{u^2}_{H^{s-1}}
\le C_s\norm{u}_\infty\norm{u}_{H^s}.
\]
It holds first for smooth solutions and then in integrated form by
approximation in the local strong solution class.

\begin{lemma}[Wave-breaking mechanism]\label{prop:breaking}
Assume that all the conditions in Lemma \ref{lem:local} hold. If the maximal lifespan of a solution to problem \eqref{eq:pde} is finite, then
\begin{equation}\label{eq:breaking}
\sup_{0\le t<\T}\norm{u(t)}_\infty<\infty,
\qquad \lim_{t\uparrow\T}\inf_{x\in\R}u_x(t,x)=-\infty.
\end{equation}
Conversely, unbounded negative slopes before a finite time prevent continuation as a strong solution across that time.
\end{lemma}

\begin{proof}
For $\T<\infty$, estimate \eqref{eq:linear} below gives $M:=\sup_{t<\T}\norm{u(t)}_\infty<\infty$.
By \eqref{eq:char} and $0\le P\le M^2$, every characteristic slope $v(t)=u_x(t,q(t,\xi))$ satisfies $v'\le-v^2+C$, where $C=|m-1|M^2$.
Hence $v(t)\le\max\{\norm{u_0'}_\infty,\sqrt C\}$, so \eqref{eq:localcontinuation} forces $\liminf_{t\uparrow\T}\inf_x u_x(t,x)=-\infty$.
Once $v<-\sqrt C$, the same differential inequality keeps $v$ decreasing; thus arbitrarily negative slopes persist, proving the full limit in \eqref{eq:breaking}.
The converse follows from the embedding $H^s(\R)\hookrightarrow W^{1,\infty}(\R)$ for $s>3/2$ and continuity of any strong continuation in $H^s$.
\end{proof}

The nonlinear terms in \eqref{eq:pde} satisfy
\[
3u_xu_{xx}+uu_{xxx}=\partial_x^2(uu_x),
\qquad uu_x=\tfrac12\partial_x(u^2).
\]
Consequently,
\[
(1-\partial_x^2)(u_t+uu_x)
=-\frac{m-1}{2}\partial_x(u^2).
\]
Since $(1-\partial_x^2)^{-1}$ is convolution with $p(x)=\frac12e^{-|x|}$, we have
\[ P_{xx}=P-u^2,\qquad P\ge0,\qquad
\abs{P_x}\le P\le\norm{u(t)}_\infty^2,
\]
in which the first identity follows by applying $1-\partial_x^2$ to $P=p*u^2$ and the remaining inequalities follow from $p\ge0$, $|p_x|=p$ almost everywhere, and $\int_\R p(x)\dd x=1$.

For each initial position $\xi\in\R$, define the characteristic by
\[
q_t(t,\xi)=u(t,q(t,\xi)),\qquad q(0,\xi)=\xi.
\]
Differentiating the above equation with respect to $\xi$ and integrating the resultant equation give rise to
\[ q_\xi(t,\xi)=\exp\left(\int_0^t u_x(r,q(r,\xi))\dd r\right)>0.
\]
Thus characteristics do not cross. Also, $|q(t,\xi)-\xi|\le\int_0^t\norm{u(r)}_\infty\dd r$, so $q(t,\cdot)$ maps $\R$ onto $\R$.

We keep the original solution and its derivative in the characteristic equations and obtain
\begin{equation}\label{eq:char}
\begin{aligned}
\frac{\mathrm d}{\mathrm dt}u(t,q(t,\xi))
 &=-\frac{m-1}{2}P_x(t,q(t,\xi)),\\
\frac{\mathrm d}{\mathrm dt}u_x(t,q(t,\xi))
 &=-u_x^2(t,q(t,\xi))
   +\frac{m-1}{2}u^2(t,q(t,\xi))
   -\frac{m-1}{2}P(t,q(t,\xi)).
\end{aligned}
\end{equation}
For smooth solutions these identities follow from the chain rule applied to \eqref{eq:nonlocal} and its spatial derivative. By Lemma~\ref{lem:local}, integrating the first equation in (\ref{eq:char}) along a characteristic gives
\[
u(t,q(t,\xi))=u_0(\xi)-\frac{m-1}{2}
\int_0^t P_x(r,q(r,\xi))\dd r,
\]
where $P_{xx}=P-u^2$ is continuous. On each compact time interval, the integrand and its $\xi$ derivative are bounded. Thus we have
\[
u_x(t,q(t,\xi))q_\xi(t,\xi)=u_0'(\xi)
-\frac{m-1}{2}\int_0^t(P-u^2)(r,q(r,\xi))q_\xi(r,\xi)\dd r,
\]
in which the right-hand side is continuously differentiable in time. Since $q_\xi>0$ and
$\partial_t q_\xi=u_x(t,q)q_\xi$, the product rule and division by $q_\xi$ yield the second identity in \eqref{eq:char}. Thus the characteristic slope is continuously differentiable in time.

\subsection{Amplitude estimates and a conserved quadratic form}
Splitting the convolution at $x$ yields
\begin{equation}\label{eq:px}
P_x(t,x)=\frac12\int_x^\infty e^{x-y}u^2(t,y)\dd y
       -\frac12\int_{-\infty}^x e^{y-x}u^2(t,y)\dd y.
\end{equation}
Each integral on the right-hand side of (\ref{eq:px}), including its factor $1/2$, lies between $0$ and $\norm{u(t)}_\infty^2/2$. The absolute value of their difference is therefore at most that same upper bound, rather than the sum of the two upper bounds. Hence
\begin{equation}\label{eq:half}
\norm{P_x(t)}_\infty\le\frac12\norm{u(t)}_\infty^2.
\end{equation}
Integrating the first identity in \eqref{eq:char}, taking the supremum in $\xi$, and using the fact that the flow is onto yields
\[
\norm{u(t)}_\infty
\le \norm{u_0}_{L^\infty}+\frac{|m-1|}{4}\int_0^t\norm{u(r)}_\infty^2\dd r.
\]
More precisely, on any compact time interval before $\T$, the characteristic time derivatives are uniformly bounded. Consequently, $t\mapsto\sup_{\xi}|u(t,q(t,\xi))|=\norm{u(t)}_\infty$ is locally Lipschitz, and
\begin{equation}\label{eq:amplitude}
\frac{\mathrm d}{\mathrm dt}\norm{u(t)}_\infty
\le\frac{|m-1|}{4}\norm{u(t)}_\infty^2
\quad\text{for almost every }t<\T.
\end{equation}
Utilizing Lemma \ref{lem:local}, if $\norm{u_0}_{L^\infty}=0$, uniqueness gives $u\equiv0$. Otherwise, the solution cannot become identically zero at a later time: uniqueness, applied backwards on that finite interval, would force $u_0=0$. Thus we assume that the initial amplitude $\norm{u_0}_{L^\infty}$ is positive. Dividing \eqref{eq:amplitude} by the squared amplitude and integrating gives rise to
\[
\frac1{\norm{u(t)}_\infty}\ge\frac1{\norm{u_0}_{L^\infty}}-\frac{|m-1|}{4}t.
\]
If $m\neq 1$, when the right-hand side is positive, we obtain
\begin{equation}\label{eq:envelope}
\norm{u(t)}_\infty
\le\frac{\norm{u_0}_{L^\infty}}{1-\frac{|m-1|}{4}\norm{u_0}_{L^\infty}t},
\end{equation}
which is used only for $t<4/(|m-1|\norm{u_0}_{L^\infty})$. For $m=1$, the characteristic value is constant, so $\norm{u(t)}_\infty=\norm{u_0}_{L^\infty}$.

A different estimate is needed on arbitrary finite time intervals. Conservation-based amplitude estimates for a generalized Degasperis-Procesi model are already reported in \cite{XZL24,LML26}. For problem \eqref{eq:pde}, we employ the following precise positive quadratic invariant, whose conservation is verified directly. Let
\begin{equation}\label{eq:energy}
\E_m(u)=\left\langle u,
(1-\partial_x^2)(m-\partial_x^2)^{-1}u\right\rangle_{L^2}.
\end{equation}
Indeed, the first equation in \eqref{eq:pde} produces
\[
(1-\partial_x^2)u_t
=-(m-\partial_x^2)(uu_x).
\]
Applying $(m-\partial_x^2)^{-1}$ and commuting the constant-coefficient operators yields
\begin{equation}\label{eq:j}
(1-\partial_x^2)(m-\partial_x^2)^{-1}u_t
=-uu_x=-\tfrac12\partial_x(u^2).
\end{equation}
The operator in \eqref{eq:energy} is self-adjoint. Therefore the product rule, followed by \eqref{eq:j}, gives
\begin{equation}\label{eq:conserve}
\begin{aligned}
\frac{\mathrm d}{\mathrm dt}\E_m(u(t))
 &=2\left\langle u,(1-\partial_x^2)(m-\partial_x^2)^{-1}u_t\right\rangle\\
 &=-2\int_\R u^2u_x\dd x
 =-\frac23\int_\R\partial_x(u^3)\dd x=0,
\end{aligned}
\end{equation}
which holds directly in the sense of Lemma \ref{lem:local}. Indeed, $u_t\in H^{s-1}\subset L^2$, the multiplier in \eqref{eq:energy} is bounded and self-adjoint on $L^2$, and $u^2u_x\in L^1$ since $u\in L^2\cap L^\infty$ and $u_x\in L^\infty$. Moreover $u^3\in W^{1,1}(\R)$ and tends to zero at both infinities. Therefore the product rule and the last integration by parts in \eqref{eq:conserve} are justified without an additional regularity assumption.

The Fourier multiplier in \eqref{eq:energy} is $(1+\xi^2)/(m+\xi^2)$. Its value lies between $\min\{1,m^{-1}\}$ and $\max\{1,m^{-1}\}$. Using Plancherel's identity yields
\[ \min\{1,m^{-1}\}\norm{u(t)}_2^2\le\E_m(u(t))
\le\max\{1,m^{-1}\}\norm{u(t)}_2^2.
\]
Combining the lower bound with conservation, and using $p\le1/2$ and $|p_x|\le1/2$, we find
\begin{equation}\label{eq:l2p}
\begin{aligned}
\norm{u(t)}_2^2&\le\max\{1,m\}\E_m(u_0),\\
\norm{P(t)}_\infty,\ \norm{P_x(t)}_\infty
&\le\frac12\max\{1,m\}\E_m(u_0).
\end{aligned}
\end{equation}
Utilizing the characteristic equation, we have
\begin{equation}\label{eq:linear}
\norm{u(t)}_\infty
\le \norm{u_0}_{L^\infty}+\frac{|m-1|}{4}\max\{1,m\}\E_m(u_0)t,
\qquad 0\le t<\T.
\end{equation}

\begin{remark} \emph{The conserved quantity is equivalent to $\norm{u}_2^2$; it is not the ordinary squared $L^2$ norm unless $m=1$. In fact, multiplying \eqref{eq:nonlocal} by $2u$ and integrating by parts gives
\[
\frac{\mathrm d}{\mathrm dt}\norm{u(t)}_2^2
=(m-1)\int_\R u_x(p*u^2)\dd x,
\]
which need not vanish. At $m=4$, \eqref{eq:energy} is the familiar DP quadratic-energy multiplier. The two amplitude bounds serve different purposes. The rational envelope \eqref{eq:envelope} depends only on $\norm{u_0}_{L^\infty}$ and gives explicit constants in the sufficient criteria. The denominator in \eqref{eq:envelope} vanishes at $t=4/(|m-1|\norm{u_0}_{L^\infty})$ when $m\ne1$; that vanishing only limits the validity interval of the estimate and does not itself prove a singularity of the PDE. The energy-based bound \eqref{eq:linear} remains finite on every prescribed finite interval. It supplies the bounded-amplitude conclusion once a slope comparison proves that the maximal lifespan is finite. No upper bound for the slope is inferred from conservation alone.}
\end{remark}

\section{An amplitude criterion for parameter \texorpdfstring{$m>0$}{m>0}}

In order to establish wave breaking criteria depending on $\norm{u_0}_{L^\infty}$ for problem (\ref{eq:pde}), we define  
\begin{equation}\label{eq:cenv}
c_1(m)=\frac{|m-1|+\sqrt{(m-1)^2+32|m-1|}}8.
\end{equation}

\begin{theorem}[Wave breaking criterion I]\label{thm:amp}
 Assume $u_0(x)\in H^s(\mathbb{R})$  with $s>\frac{3}{2}$. For $m>0$, if some $x_0\in\R$ satisfies
\begin{equation}\label{eq:ampcrit}
u_0'(x_0)<-c_1(m)\norm{u_0}_{L^\infty},
\end{equation}
then the solution to problem (\ref{eq:pde}) undergoes wave breaking in finite time.  For $m\ne1$, its lifespan satisfies
\begin{equation}\label{eq:amptime}
\T\le\frac{4}{|m-1|\norm{u_0}_{L^\infty}}
\left(1-\exp\left\{-\frac{|m-1|}
{4[-u_0'(x_0)/\norm{u_0}_{L^\infty}-c_1(m)]}\right\}\right)
<\frac4{|m-1|\norm{u_0}_{L^\infty}}.
\end{equation}
For $m=1$ and $u_0'(x_0)<0$, $\T\le-1/u_0'(x_0)$.
\end{theorem}
\begin{proof}
We use the characteristic $q(t,x_0)$ already constructed in Section~2.
In particular, $q(0,x_0)=x_0$ and
\[
\frac{\mathrm d}{\mathrm dt}u_x(t,q(t,x_0))
=-u_x^2(t,q(t,x_0))
+\frac{m-1}{2}u^2(t,q(t,x_0))
-\frac{m-1}{2}P(t,q(t,x_0)).
\]
As justified after \eqref{eq:char}, the characteristic slope is
continuously differentiable in time for the stated regularity $s>3/2$.
Thus the differentiations and integrations below are valid on every
compact time interval contained in $[0,\T)$. Also,
$\norm{u_0}_{L^\infty}>0$: otherwise the continuous initial profile
would vanish identically, and the strict inequality \eqref{eq:ampcrit}
could not hold.

\smallskip
\noindent\textbf{The case $m=1$.}
Here $c_1(1)=0$, so \eqref{eq:ampcrit} gives $u_0'(x_0)<0$.
The characteristic slope equation becomes
\[
\frac{\mathrm d}{\mathrm dt}u_x(t,q(t,x_0))
=-u_x^2(t,q(t,x_0))\le0.
\]
Consequently,
\begin{equation}\label{eq:burgersnegative}
u_x(t,q(t,x_0))\le u_0'(x_0)<0,\qquad 0\le t<\T.
\end{equation} Dividing by its square is therefore legitimate and gives
\[
\frac{\mathrm d}{\mathrm dt}
\frac{1}{u_x(t,q(t,x_0))}=1.
\]
Integration from $0$ to $t$ yields
\begin{equation}\label{eq:burgersreciprocal}
\frac{1}{u_x(t,q(t,x_0))}
=\frac{1}{u_0'(x_0)}+t,
\qquad
u_x(t,q(t,x_0))
=\frac{u_0'(x_0)}{1+t u_0'(x_0)}.
\end{equation}
If $\T>t_B:=-1/u_0'(x_0)$, the first equality in \eqref{eq:burgersreciprocal} evaluated at $t=t_B$ gives
\begin{equation}\label{eq:burgerszero}
\frac{1}{u_x(t_B,q(t_B,x_0))}
=\frac{1}{u_0'(x_0)}+t_B=0.
\end{equation}
Equality \eqref{eq:burgerszero} contradicts inequality \eqref{eq:burgersnegative}, which gives a finite strictly negative slope and hence a strictly negative reciprocal at $t=t_B$. Hence
$\T\le-1/u_0'(x_0)<\infty$. Thus the solution has a finite maximal existence time in this case.
The characteristic value of $u$ is constant when $m=1$ by
\eqref{eq:char}; since the flow is onto,
$\norm{u(t)}_\infty=\norm{u_0}_{L^\infty}$.
Lemma~\ref{prop:breaking} then gives the claimed wave breaking.

\smallskip
\noindent\textbf{The case $m\ne1$: the slope estimate.}
In the remainder of the proof, consider only times
\[
0\le t<\min\left\{\T,
\frac{4}{|m-1|\norm{u_0}_{L^\infty}}\right\}.
\]
On the comparison interval,
$0<1-\frac{|m-1|}{4}\norm{u_0}_{L^\infty}t\le1$, and
\eqref{eq:envelope} gives
\[
\norm{u(t)}_\infty^2
\le\frac{\norm{u_0}_{L^\infty}^2}
{\left(1-\frac{|m-1|}{4}\norm{u_0}_{L^\infty}t\right)^2}.
\]
For $m>1$, the nonnegativity of $P$ implies
\[
\begin{aligned}
\frac{\mathrm d}{\mathrm dt}u_x(t,q(t,x_0))
&\le-u_x^2(t,q(t,x_0))
+\frac{m-1}{2}u^2(t,q(t,x_0))\\
&\le-u_x^2(t,q(t,x_0))
+\frac{|m-1|}{2}\norm{u(t)}_\infty^2.
\end{aligned}
\]
For $0<m<1$, the same characteristic identity instead reads
\[
\begin{aligned}
\frac{\mathrm d}{\mathrm dt}u_x(t,q(t,x_0))
={}&-u_x^2(t,q(t,x_0))
-\frac{1-m}{2}u^2(t,q(t,x_0))\\
&+\frac{1-m}{2}P(t,q(t,x_0)).
\end{aligned}
\]
Discarding the nonpositive local term and using
$P(t,q(t,x_0))\le\norm{u(t)}_\infty^2$ gives the identical upper
bound. Therefore, for both parameter ranges,
\begin{equation}\label{eq:ampdirect}
\begin{aligned}
\frac{\mathrm d}{\mathrm dt}u_x(t,q(t,x_0))
&\le-u_x^2(t,q(t,x_0))
+\frac{|m-1|}{2}\norm{u(t)}_\infty^2\\
&\le-u_x^2(t,q(t,x_0))
+\frac{|m-1|\norm{u_0}_{L^\infty}^2}
{2\left(1-\frac{|m-1|}{4}\norm{u_0}_{L^\infty}t\right)^2}.
\end{aligned}
\end{equation}

\smallskip
\noindent\textbf{The exact cancellation supplied by $c_1(m)$.}
The constant in \eqref{eq:cenv} satisfies
\[
\begin{aligned}
c_1^2(m)-\frac{|m-1|}{4}c_1(m)
&=\frac{\left(|m-1|+\sqrt{(m-1)^2+32|m-1|}\right)^2}{64}\\
&\quad-\frac{2|m-1|\left(|m-1|+
\sqrt{(m-1)^2+32|m-1|}\right)}{64}\\
&=\frac{(m-1)^2+32|m-1|-(m-1)^2}{64}
=\frac{|m-1|}{2}.
\end{aligned}
\]
Moreover,
\[
2c_1(m)-\frac{|m-1|}{4}
=\frac{\sqrt{(m-1)^2+32|m-1|}}{4}>0.
\]
These two identities will respectively cancel the constant term and
give the sign of the remaining linear term.

Apply the product rule directly, without changing the solution
variables, and use \eqref{eq:ampdirect} to derive that
\[
\begin{aligned}
&\frac{\mathrm d}{\mathrm dt}
\left[-\left(1-\frac{|m-1|}{4}\norm{u_0}_{L^\infty}t\right)
u_x(t,q(t,x_0))-c_1(m)\norm{u_0}_{L^\infty}\right]\\
&\quad=\frac{|m-1|}{4}\norm{u_0}_{L^\infty}u_x(t,q(t,x_0))\\
&\qquad\quad-\left(1-\frac{|m-1|}{4}\norm{u_0}_{L^\infty}t\right)
\frac{\mathrm d}{\mathrm dt}u_x(t,q(t,x_0))\\
&\quad\ge\left(1-\frac{|m-1|}{4}\norm{u_0}_{L^\infty}t\right)
u_x^2(t,q(t,x_0))\\
&\qquad\quad+\frac{|m-1|}{4}\norm{u_0}_{L^\infty}u_x(t,q(t,x_0))
-\frac{|m-1|\norm{u_0}_{L^\infty}^2}
{2\left(1-\frac{|m-1|}{4}\norm{u_0}_{L^\infty}t\right)}.
\end{aligned}
\]
Expanding the following
square and product gives
\[
\begin{aligned}
&\frac{\left[-\left(1-\frac{|m-1|}{4}\norm{u_0}_{L^\infty}t\right)
u_x(t,q(t,x_0))-c_1(m)\norm{u_0}_{L^\infty}\right]^2}
{1-\frac{|m-1|}{4}\norm{u_0}_{L^\infty}t}\\
&\quad+\frac{\left(2c_1(m)-\frac{|m-1|}{4}\right)
\norm{u_0}_{L^\infty}}
{1-\frac{|m-1|}{4}\norm{u_0}_{L^\infty}t}\\
&\qquad\quad{}\times
\left[-\left(1-\frac{|m-1|}{4}\norm{u_0}_{L^\infty}t\right)
u_x(t,q(t,x_0))-c_1(m)\norm{u_0}_{L^\infty}\right]\\
&=\left(1-\frac{|m-1|}{4}\norm{u_0}_{L^\infty}t\right)
u_x^2(t,q(t,x_0))\\
&\quad+2c_1(m)\norm{u_0}_{L^\infty}u_x(t,q(t,x_0))
+\frac{c_1^2(m)\norm{u_0}_{L^\infty}^2}
{1-\frac{|m-1|}{4}\norm{u_0}_{L^\infty}t}\\
&\quad-\left(2c_1(m)-\frac{|m-1|}{4}\right)
\norm{u_0}_{L^\infty}u_x(t,q(t,x_0))\\
&\quad-\frac{\left(2c_1(m)-\frac{|m-1|}{4}\right)
c_1(m)\norm{u_0}_{L^\infty}^2}
{1-\frac{|m-1|}{4}\norm{u_0}_{L^\infty}t}\\
&=\left(1-\frac{|m-1|}{4}\norm{u_0}_{L^\infty}t\right)
u_x^2(t,q(t,x_0))\\
&\quad+\frac{|m-1|}{4}\norm{u_0}_{L^\infty}u_x(t,q(t,x_0))\\
&\quad+\frac{\left[-c_1^2(m)+\frac{|m-1|}{4}c_1(m)\right]
\norm{u_0}_{L^\infty}^2}
{1-\frac{|m-1|}{4}\norm{u_0}_{L^\infty}t}\\
&=\left(1-\frac{|m-1|}{4}\norm{u_0}_{L^\infty}t\right)
u_x^2(t,q(t,x_0))\\
&\quad+\frac{|m-1|}{4}\norm{u_0}_{L^\infty}u_x(t,q(t,x_0))
-\frac{|m-1|\norm{u_0}_{L^\infty}^2}
{2\left(1-\frac{|m-1|}{4}\norm{u_0}_{L^\infty}t\right)}.
\end{aligned}
\]
Combining the product-rule estimate with the algebraic identity yields
\begin{equation}\label{eq:ratio}
\begin{aligned}
&\frac{\mathrm d}{\mathrm dt}
\left[-\left(1-\frac{|m-1|}{4}\norm{u_0}_{L^\infty}t\right)
u_x(t,q(t,x_0))-c_1(m)\norm{u_0}_{L^\infty}\right]\\
&\quad\ge
\frac{\left[-\left(1-\frac{|m-1|}{4}\norm{u_0}_{L^\infty}t\right)
u_x(t,q(t,x_0))-c_1(m)\norm{u_0}_{L^\infty}\right]^2}
{1-\frac{|m-1|}{4}\norm{u_0}_{L^\infty}t}\\
&\qquad\quad+\frac{\left(2c_1(m)-\frac{|m-1|}{4}\right)
\norm{u_0}_{L^\infty}}
{1-\frac{|m-1|}{4}\norm{u_0}_{L^\infty}t}\\
&\qquad\qquad{}\times
\left[-\left(1-\frac{|m-1|}{4}\norm{u_0}_{L^\infty}t\right)
u_x(t,q(t,x_0))-c_1(m)\norm{u_0}_{L^\infty}\right].
\end{aligned}
\end{equation}

\smallskip
\noindent\textbf{Persistence of the strict sign.}
At $t=0$, the expression in square brackets in \eqref{eq:ratio} is positive by \eqref{eq:ampcrit}:
\begin{equation}\label{eq:ampinitialpositive}
-u_0'(x_0)-c_1(m)\norm{u_0}_{L^\infty}>0.
\end{equation}
Its continuity makes it positive on a
nonempty initial time interval. As long as it is positive, both
terms on the right-hand side of \eqref{eq:ratio} are nonnegative,
and the first is strictly positive. The expression is consequently
increasing on that interval and is at least its strictly positive
initial value. If it had a first zero $t_1$ before either $\T$ or
$4/(|m-1|\norm{u_0}_{L^\infty})$, then
\begin{equation}\label{eq:ampfirstzero}
-\left(1-\frac{|m-1|}{4}\norm{u_0}_{L^\infty}t_1\right)
u_x(t_1,q(t_1,x_0))-c_1(m)\norm{u_0}_{L^\infty}=0.
\end{equation}
Integrating \eqref{eq:ratio} on $[0,t_1)$ and using continuity and \eqref{eq:ampinitialpositive} gives
\begin{equation}\label{eq:ampfirstpositive}
\begin{aligned}
&-\left(1-\frac{|m-1|}{4}\norm{u_0}_{L^\infty}t_1\right)
u_x(t_1,q(t_1,x_0))-c_1(m)\norm{u_0}_{L^\infty}\\
&\qquad\ge-u_0'(x_0)-c_1(m)\norm{u_0}_{L^\infty}>0.
\end{aligned}
\end{equation}
Equality \eqref{eq:ampfirstzero} contradicts inequality \eqref{eq:ampfirstpositive}. It follows that throughout the comparison interval
\[
\begin{aligned}
&-\left(1-\frac{|m-1|}{4}\norm{u_0}_{L^\infty}t\right)
u_x(t,q(t,x_0))-c_1(m)\norm{u_0}_{L^\infty}\\
&\qquad\ge-u_0'(x_0)-c_1(m)\norm{u_0}_{L^\infty}>0.
\end{aligned}
\]
We may therefore discard the last, nonnegative term in
\eqref{eq:ratio}, divide by the square of the positive expression,
and use the chain rule for its reciprocal. We obtain
\[
\begin{aligned}
&\frac{\mathrm d}{\mathrm dt}
\left(\frac{1}
{-\left(1-\frac{|m-1|}{4}\norm{u_0}_{L^\infty}t\right)
u_x(t,q(t,x_0))-c_1(m)\norm{u_0}_{L^\infty}}\right)\\
&\qquad\le-\frac{1}
{1-\frac{|m-1|}{4}\norm{u_0}_{L^\infty}t}.
\end{aligned}
\]
Integrating the reciprocal differential inequality from $0$ to $t$ gives
\begin{equation}\label{eq:inverse}
\begin{aligned}
0<&\frac{1}
{-\left(1-\frac{|m-1|}{4}\norm{u_0}_{L^\infty}t\right)
u_x(t,q(t,x_0))-c_1(m)\norm{u_0}_{L^\infty}}\\
\le{}&\frac{1}{-u_0'(x_0)-c_1(m)\norm{u_0}_{L^\infty}}
-\int_0^t\frac{\dd r}
{1-\frac{|m-1|}{4}\norm{u_0}_{L^\infty}r}\\
={}&\frac{1}{-u_0'(x_0)-c_1(m)\norm{u_0}_{L^\infty}}\\
&+\frac{4}{|m-1|\norm{u_0}_{L^\infty}}
\log\left(1-\frac{|m-1|}{4}\norm{u_0}_{L^\infty}t\right).
\end{aligned}
\end{equation}
Here the logarithm is defined because its argument is positive;
the last equality follows by differentiating that logarithm, whose
derivative is
\[
-\frac{|m-1|\norm{u_0}_{L^\infty}}
{4\left(1-\frac{|m-1|}{4}\norm{u_0}_{L^\infty}r\right)}.
\]

\smallskip
\noindent\textbf{The lifespan bound and wave breaking.}
The strict hypothesis also gives
\[
-\frac{u_0'(x_0)}{\norm{u_0}_{L^\infty}}-c_1(m)>0.
\]
Since $|m-1|>0$, it follows that
\[
0<\exp\left\{-\frac{|m-1|}
{4[-u_0'(x_0)/\norm{u_0}_{L^\infty}-c_1(m)]}\right\}<1.
\]
Consequently the time displayed on the right-hand side of
\eqref{eq:amptime} is strictly positive and strictly smaller than
$4/(|m-1|\norm{u_0}_{L^\infty})$.
Suppose, for a contradiction, that the solution existed beyond
that time. We could then apply \eqref{eq:inverse}  when
\begin{equation}\label{eq:ampcomparison-time}
t=\frac{4}{|m-1|\norm{u_0}_{L^\infty}}
\left(1-\exp\left\{-\frac{|m-1|}
{4[-u_0'(x_0)/\norm{u_0}_{L^\infty}-c_1(m)]}\right\}\right).
\end{equation}
From  \eqref{eq:ampcomparison-time}, direct substitution gives
\begin{equation}\label{eq:ampcomparison-log}
\log\left(1-\frac{|m-1|}{4}\norm{u_0}_{L^\infty}t\right)
=-\frac{|m-1|}
{4[-u_0'(x_0)/\norm{u_0}_{L^\infty}-c_1(m)]}.
\end{equation}
The final right-hand side of \eqref{eq:inverse} would therefore be
\begin{equation}\label{eq:ampcomparison-zero}
\begin{aligned}
&\frac{1}{-u_0'(x_0)-c_1(m)\norm{u_0}_{L^\infty}}\\
&\quad-\frac{4}{|m-1|\norm{u_0}_{L^\infty}}
\frac{|m-1|}
{4[-u_0'(x_0)/\norm{u_0}_{L^\infty}-c_1(m)]}\\
&=\frac{1}{-u_0'(x_0)-c_1(m)\norm{u_0}_{L^\infty}}\\
&\quad-\frac{1}
{\norm{u_0}_{L^\infty}
[-u_0'(x_0)/\norm{u_0}_{L^\infty}-c_1(m)]}
=0.
\end{aligned}
\end{equation}
Equality \eqref{eq:ampcomparison-zero} and \eqref{eq:ampcomparison-log} make the final upper bound in \eqref{eq:inverse} equal to zero when \eqref{eq:ampcomparison-time} holds. Inequality \eqref{eq:inverse} would then require the same reciprocal to be both strictly positive and at most zero. Thus equality \eqref{eq:ampcomparison-zero} contradicts inequality \eqref{eq:inverse}, and \eqref{eq:amptime} follows, including its strict upper bound $4/(|m-1|\norm{u_0}_{L^\infty})$. The evaluation uses only the assumption that the time $t$ in \eqref{eq:ampcomparison-time} is smaller than $\T$. This contradiction shows that the solution cannot persist beyond the displayed finite time.

In particular, $\T<\infty$. To identify the finite-time breakdown
as wave breaking, use the amplitude estimate \eqref{eq:linear}:
\[
\begin{aligned}
\sup_{0\le t<\T}\norm{u(t)}_\infty
&\le\norm{u_0}_{L^\infty}
+\frac{|m-1|}{4}\max\{1,m\}\E_m(u_0)\T\\
&<\infty.
\end{aligned}
\]
Lemma~\ref{prop:breaking} now gives
\[
\lim_{t\uparrow\T}\inf_{x\in\R}u_x(t,x)=-\infty.
\]
The amplitude stays bounded while the negative slope becomes
unbounded, which proves the asserted wave breaking and completes
the proof.
\end{proof}

\begin{remark}\emph{[What the smaller constant improves]\label{rem:old}
If one used the weaker amplitude inequality
$\frac{\mathrm d}{\mathrm dt}\norm{u(t)}_\infty
\le\frac{|m-1|}{2}\norm{u(t)}_\infty^2$,
the same argument would give
\[ c_2(m)
=\frac{|m-1|+\sqrt{(m-1)^2+8|m-1|}}4.
\]
For every $m\ne1$, $c_1(m)<c_2(m)$. Both constants multiply the same initial amplitude, so a smaller constant admits slopes that need not satisfy the earlier, weaker-envelope condition. The only change in the comparison is the estimate for $P_x$: the slope equation and the observation point are identical. At $m=1$, both constants vanish and both conditions reduce to a negative initial slope.\\
The improvement applies to $0<m<1$ as well as $m>1$, because the slope estimate discards a different nonnegative term on the two parameter ranges. The constant $c_2$ is introduced only as a benchmark for the calculation; the inequality $c_1<c_2$ does not establish optimality among all possible wave breaking criteria. The lifespan bound in Theorem~\ref{thm:amp} also remains an upper bound, rather than an exact breaking time.}
\end{remark}

\section{A single-point criterion for \texorpdfstring{$1\le m\le4$}{1 <= m <= 4}}

The coefficient $\beta_0=\beta_0(m)$ is defined implicitly by
\begin{equation}
  m-1=\frac{4\beta_0^2(1+2\beta_0)}{1+3\beta_0},
  \qquad 1\leq m\leq4,\quad 0\leq\beta_0\leq1.
  \label{eq:implicit}
\end{equation}
The explicit expression of $\beta_0$ is
\begin{equation}
  \boxed{\displaystyle
  \beta_0(m)=\frac{\sqrt{18m-14}}{6}
  \cos\!\left[\frac{1}{3}\arccos\!\left(
  \frac{27m-31}{\sqrt{2(9m-7)^3}}\right)\right]-\frac{1}{6}.}
  \label{eq:explicit}
\end{equation}
Here $\arccos$ is the principal real branch with values in $[0,\pi]$.
The formula is the largest real root of
$8\beta_0^3+4\beta_0^2-3(m-1)\beta_0-(m-1)=0$,
obtained by substituting $\beta_0=y-1/6$ and using the trigonometric
formula for the depressed cubic. On $1\le m\le4$, this root belongs
to $[0,1]$. In particular,
\[
\beta_0(1)=0,\qquad \beta_0(4)=1,\qquad
0<\beta_0(m)<\sqrt{\frac{m-1}{3}}<1\quad(1<m<4).
\]
Indeed, \eqref{eq:implicit} gives
$m-1-3\beta_0^2=\beta_0^2(1-\beta_0)/(1+3\beta_0)>0$
in the open interval. Thus the coefficient used in
Theorem~\ref{thm:local} strictly improves the simpler coefficient
$\sqrt{(m-1)/3}$ for $1<m<4$.

\begin{figure}[htbp]
\centering
\begin{tikzpicture}
\begin{axis}[
  width=0.96\textwidth,
  height=8.5cm,
  xmin=1, xmax=4,
  ymin=0, ymax=1.06,
  xlabel={$m$},
  ylabel={$\beta_0$},
  label style={font=\large,text=ink},
  tick label style={font=\small,text=ink},
  xtick={1,1.5,2,2.5,3,3.5,4},
  ytick={0,0.2,0.4,0.6,0.8,1},
  scaled ticks=false,
  tick align=outside,
  axis line style={ink!65},
  tick style={ink!65},
  grid=major,
  major grid style={draw=ink!12,line width=0.3pt},
  clip=false,
]
  \addplot[
    color=curve,
    line width=1.4pt,
    domain=0:1,
    samples=601,
    variable=\b
  ] ({1+4*\b^2*(1+2*\b)/(1+3*\b)},{\b});
  \addplot[
    only marks,
    mark=*,
    mark size=2.4pt,
    color=curve
  ] coordinates {(1,0) (4,1)};
  \node[anchor=south west,font=\small,text=ink,
    xshift=6pt,yshift=4pt] at (axis cs:1,0) {$(1,0)$};
  \node[anchor=south east,font=\small,text=ink,
    xshift=-6pt,yshift=4pt] at (axis cs:4,1) {$(4,1)$};
\end{axis}
\end{tikzpicture}
\caption{The function $\beta_0(m)$ on its full domain $[1,4]$.}
\end{figure}
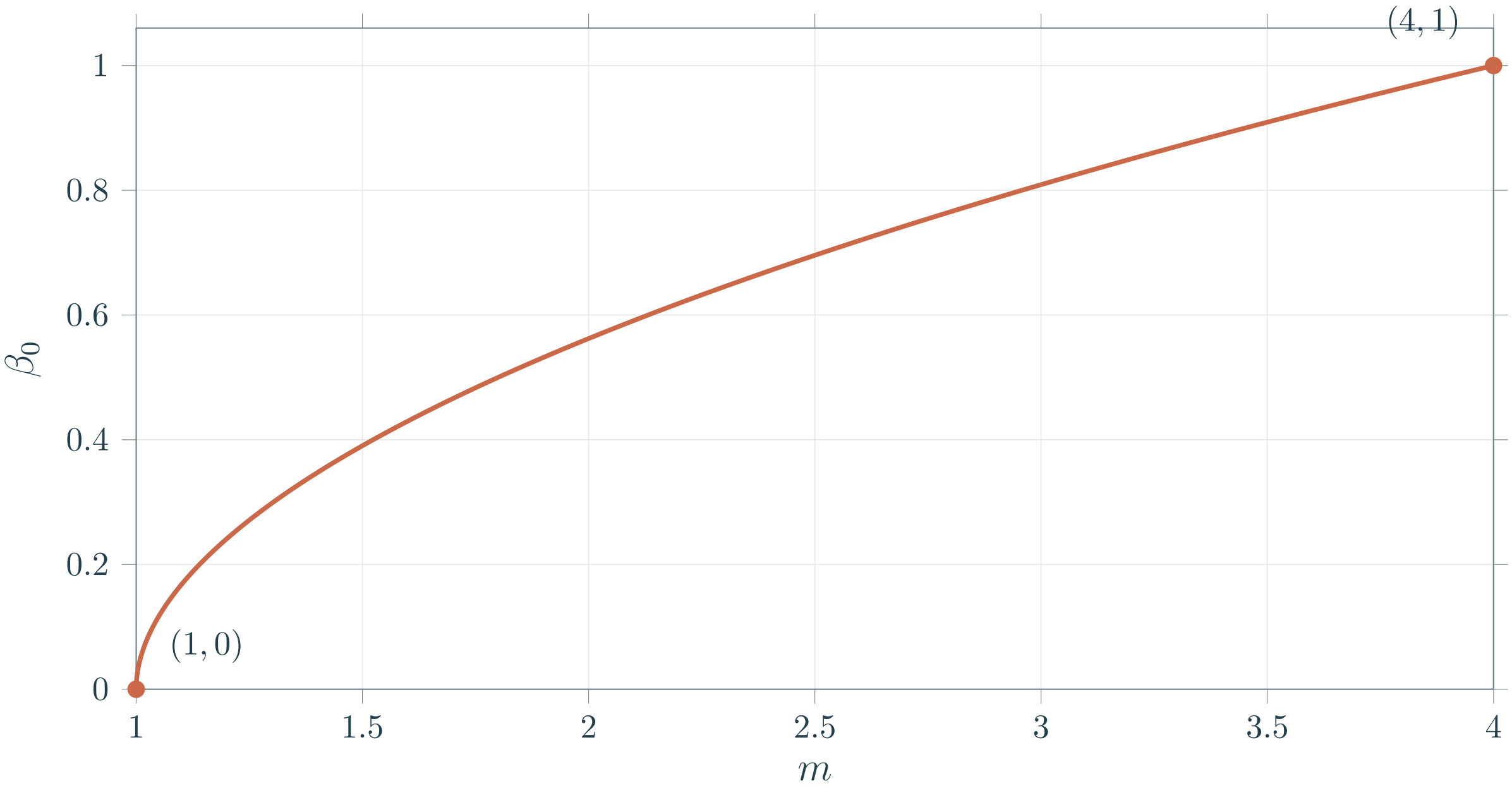

\newpage

\begin{theorem}[Wave breaking criterion II]\label{thm:local}
Let $1\le m\le4$, $s>3/2$, and $u_0\in H^s(\R)$. Let
$\beta_0=\beta_0(m)\in[0,1]$ be the unique solution of
\eqref{eq:implicit}.
If some $x_0\in\R$ satisfies
\begin{equation}\label{eq:localcrit}
u_0'(x_0)<-\beta_0\abs{u_0(x_0)},
\end{equation}
then the corresponding strong solution to problem \eqref{eq:pde}
undergoes wave breaking in finite time. More precisely, set
\[
Z_0:=\sup_{y\in\R}\bigl[-u_0'(y)-\beta_0|u_0(y)|\bigr]>0.
\]
Its maximal lifespan satisfies
\begin{equation}\label{eq:localtime}
0<\T\le\frac1{Z_0}
\le\frac1{-u_0'(x_0)-\beta_0|u_0(x_0)|}<\infty.
\end{equation}
In particular, $\beta_0(1)=0$ and $\beta_0(4)=1$; at $m=1$ the
pointwise upper bound is $-1/u_0'(x_0)$.
\end{theorem}
\begin{proof}
Throughout the proof, write $\beta=\beta_0(m)$ and $k=m-1$.
We know that  $\beta$ is well defined, and $0<\beta\le1$ when $1<m\le4$.

If $m=1$, the characteristic slope equation in \eqref{eq:char} gives
\[
u_x(t,q(t,\xi))=\frac{u_0'(\xi)}{1+t u_0'(\xi)}
\]
as long as the strong solution exists. Since $u_0'$ is continuous and
tends to zero at infinity, its negative minimum is attained, and
$Z_0=\max_{\xi}[-u_0'(\xi)]>0$. The formula prevents a strong solution
from existing beyond $1/Z_0$. Lemma~\ref{prop:breaking} then proves
wave breaking and \eqref{eq:localtime} in this case.

Assume henceforth that $1<m\le4$. Define the spatial defect maximum
\begin{equation}\label{eq:z}
Z(t):=\sup_{y\in\R}\bigl[-u_x(t,y)-\beta|u(t,y)|\bigr],
\qquad 0\le t<\T.
\end{equation}
We shall prove $Z'(t)\ge Z(t)^2$ for almost every time at which $Z(t)>0$.
The characteristic identities \eqref{eq:char} are valid at the stated
regularity, as justified in Section~2.

Fix such a time $t$ and choose a maximizing point $x$. A maximizer
exists because $u(t,\cdot)$ and $u_x(t,\cdot)$ are continuous and tend
to zero at both spatial infinities, whereas $Z(t)>0$. Suppressing the
time variable temporarily, put $v=|u(t,x)|$ and $Z=Z(t)$. By definition,
\begin{equation}\label{eq:spatiallower}
u_x(t,y)+\beta|u(t,y)|\ge-Z\quad(y\in\R),
\qquad -u_x(t,x)=Z+\beta v.
\end{equation}

\smallskip
\noindent\textbf{A one-sided convolution estimate.}
Suppose first that $u(t,x)>0$ and set $f(r)=u(t,x+r)$ for $r\ge0$.
On every interval starting at $r=0$ on which $f$ remains positive,
\eqref{eq:spatiallower} gives $f'+\beta f\ge-Z$. Multiplication by
$e^{\beta r}$ and integration yield
\begin{equation}\label{eq:profilelower}
f(r)\ge v e^{-\beta r}-\frac Z\beta(1-e^{-\beta r})=:L(r).
\end{equation}
The function $L$ is strictly decreasing and has a unique positive
zero. The profile cannot vanish before that zero. Indeed, if a first
zero $r_0$ occurred while $L(r_0)>0$, continuity would give
\begin{equation}\label{eq:profilefirstzero}
f(r_0)=0,
\end{equation}
whereas the integrated inequality would give
\begin{equation}\label{eq:profilefirstpositive}
f(r_0)\ge L(r_0)>0,
\end{equation}
a contradiction. It follows that $f^2(r)\ge L^2(r)$ whenever
$L(r)>0$. Write $a_r=v e^{-\beta r}$ and
$b_r=(Z/\beta)(1-e^{-\beta r})$. If $a_r>b_r$, this implies
$f^2(r)\ge a_r^2-2a_rb_r$; if $a_r\le b_r$, the same inequality
holds because $a_r^2-2a_rb_r\le0$. Hence, for every $r\ge0$,
\[
u^2(t,x+r)\ge v^2e^{-2\beta r}
-\frac{2vZ}{\beta}e^{-\beta r}(1-e^{-\beta r}).
\]
Using
\[
\int_0^\infty e^{-(1+2\beta)r}\dd r=\frac1{1+2\beta},\qquad
\int_0^\infty e^{-(1+\beta)r}(1-e^{-\beta r})\dd r
=\frac{\beta}{(1+\beta)(1+2\beta)},
\]
we obtain
\begin{equation}\label{eq:oneside}
\int_0^\infty e^{-r}u^2(t,x+r)\dd r
\ge\frac{v^2}{1+2\beta}
-\frac{2vZ}{(1+\beta)(1+2\beta)}.
\end{equation}
If $u(t,x)<0$, use $f(r)=-u(t,x-r)$ instead. Its derivative is
$u_x(t,x-r)$, so the identical argument proves \eqref{eq:oneside}
with $x+r$ replaced by $x-r$.

For $u(t,x)>0$, splitting the kernel at $x$ gives
\[
P(t,x)+\beta P_x(t,x)
=\frac{1+\beta}{2}\int_0^\infty e^{-r}u^2(t,x+r)\dd r
+\frac{1-\beta}{2}\int_0^\infty e^{-r}u^2(t,x-r)\dd r.
\]
For $u(t,x)<0$, the two half-lines are interchanged in
$P+\beta\sgn(u)P_x$. Because $\beta\le1$, the unused integral has a
nonnegative coefficient. Dropping it and applying \eqref{eq:oneside}
therefore yields, whenever $v>0$,
\begin{equation}\label{eq:pbound}
P(t,x)+\beta\sgn(u(t,x))P_x(t,x)
\ge\frac{1+\beta}{2(1+2\beta)}v^2-\frac{vZ}{1+2\beta}.
\end{equation}

\smallskip
\noindent\textbf{Growth of the maximal defect.}
Follow the characteristic passing through $(t,x)$ and denote the
material derivative along it by $D_t$. If $u(t,x)\ne0$,
\eqref{eq:char} and \eqref{eq:pbound} imply
\[
\begin{aligned}
D_t(-u_x-\beta|u|)
&=u_x^2-\frac k2u^2+\frac k2\bigl(P+\beta\sgn(u)P_x\bigr)\\
&\ge (Z+\beta v)^2-\frac k2v^2
 +\frac k2\left(\frac{1+\beta}{2(1+2\beta)}v^2
 -\frac{vZ}{1+2\beta}\right)\\
&=Z^2+\left(2\beta-\frac{k}{2(1+2\beta)}\right)vZ
 +\left(\beta^2-\frac{k(1+3\beta)}{4(1+2\beta)}\right)v^2.
\end{aligned}
\]
The defining relation \eqref{eq:implicit} is precisely what cancels
the last coefficient. Substituting
$k=4\beta^2(1+2\beta)/(1+3\beta)$ also gives
\begin{equation}\label{eq:zalgebra}
D_t(-u_x-\beta|u|)
\ge Z^2+\frac{2\beta(1+2\beta)}{1+3\beta}vZ
\ge Z^2.
\end{equation}
This calculation uses $\beta=\beta_0(m)$ throughout.

If the maximizing point satisfies $u(t,x)=0$, use a right derivative
along its characteristic. The first identity in \eqref{eq:char}
gives $D_t^+|u|=(k/2)|P_x(t,x)|$ there. Consequently,
\begin{equation}\label{eq:zeroabs}
D_t^+(-u_x-\beta|u|)
=u^2_x(t,x)+\frac k2\bigl(P(t,x)-\beta|P_x(t,x)|\bigr)
\ge u^2_x(t,x)=Z^2(t),
\end{equation}
since $|P_x|\le P$ and $0<\beta\le1$.

For completeness, we justify passage from a maximizing characteristic
to the supremum. On every compact interval $[0,T]\subset[0,\T)$,
$u$, $u_x$, $P$ and $P_x$ are uniformly bounded. By \eqref{eq:char},
the functions
\[
F(t,\xi):=-u_x(t,q(t,\xi))-\beta|u(t,q(t,\xi))|
\]
are Lipschitz in time with a common constant independent of $\xi$.
The flow is onto, so $Z(t)=\sup_{\xi\in\R}F(t,\xi)$; thus $Z$ is
locally Lipschitz and differentiable almost everywhere.
At any time with $Z(t)>0$, fix a maximizing label $\xi_t$. For $h>0$,
\[
Z(t+h)-Z(t)\ge F(t+h,\xi_t)-F(t,\xi_t).
\]
Taking the lower limit of the right difference quotients and using
\eqref{eq:zalgebra} or \eqref{eq:zeroabs} proves
\begin{equation}\label{eq:supineq}
Z'(t)\ge Z^2(t)
\quad\text{for almost every }t<\T\text{ with }Z(t)>0.
\end{equation}
No spatial differentiation of $u_x$ is used in this argument.

Initially $Z(0)=Z_0\ge-u_0'(x_0)-\beta|u_0(x_0)|>0$.
On the connected interval of positivity containing zero,
\eqref{eq:supineq} makes $Z$ nondecreasing. Continuity rules out a
finite endpoint of that interval inside $[0,\T)$, so $Z(t)>0$ for
all $t<\T$. Dividing \eqref{eq:supineq} by $Z^2(t)$ and integrating
gives
\begin{equation}\label{eq:localreciprocal}
0<\frac1{Z(t)}\le\frac1{Z_0}-t
\le\frac1{-u_0'(x_0)-\beta|u_0(x_0)|}-t,
\qquad 0\le t<\T.
\end{equation}
Set
\begin{equation}\label{eq:localcomparison-time}
t_L:=\frac1{Z_0}>0.
\end{equation}
If $\T>t_L$, the solution and \eqref{eq:localreciprocal} are valid
at $t=t_L$, while
\begin{equation}\label{eq:localcomparison-zero}
\frac1{Z_0}-t_L=0.
\end{equation}
This contradicts the strict positivity of $1/Z(t_L)$. Hence
$\T\le t_L$, proving \eqref{eq:localtime}. Finally,
Lemma~\ref{prop:breaking} yields
\[
\sup_{0\le t<\T}\norm{u(t)}_\infty<\infty,
\qquad \lim_{t\uparrow\T}\inf_{x\in\R}u_x(t,x)=-\infty,
\]
which is the asserted wave breaking.
\end{proof}

\begin{remark}\emph{[Local hypothesis and location of breaking]\label{rem:location} The author examines that when replacing $\beta_0(m)$ with $\sqrt{\frac{m-1}{3}}$, the wave breaking criterion in Theorem \ref{thm:local} is still validation. However, $0<\beta_0(m)<\sqrt{\frac{m-1}{3}}$ holds if $1<m<4$. This is why we choose $\beta_0(m)$ to investigate the wave breaking phenomenon of problem (\ref{eq:pde}).
Condition \eqref{eq:localcrit} is local in its initial-data requirement: only $u_0(x_0)$ and $u_0'(x_0)$ enter. The convolution estimate in the proof is obtained at a point maximizing $-u_x-\beta_0(m)|u|$. That point may change with time. Thus the theorem proves that the solution breaks within the stated time, without identifying the characteristic on which the first singularity occurs.\\
The observed point supplies a lower bound for the initial spatial maximum. If that maximum is known, the argument gives the possibly smaller upper bound equal to its reciprocal. At a zero of $u_0$, any negative initial slope satisfies the criterion. At $m=4$ its coefficient is exactly $1$, whereas the endpoint $m=1$ is covered separately by the Burgers formula. The restriction $m\le4$ ensures $\beta_0(m)\le1$, so the unused one-sided kernel coefficient is nonnegative. The defining relation for $\beta_0$ makes the final coefficient of $u^2$ in the defect inequality exactly zero.}
\end{remark}

\begin{corollary}[Rapid decay]\label{cor:decay}
Suppose that $u_0\in H^s(\mathbb{R})$ with $s>\frac{3}{2}$.
Let $1<m\le4$, and let $\beta_0(m)$ be defined by \eqref{eq:implicit}. If $u_0\not\equiv0$ and
\begin{equation}\label{eq:rapiddecay} u_0(x)=o\left(e^{-\beta_0(m)\,|x|}\right)
\quad\text{as }|x|\to\infty,
\end{equation}
then the solution to problem (\ref{eq:pde}) undergoes wave breaking. In particular, every nonzero compactly supported smooth profile breaks. At $m=1$, every nonzero $H^s(\R)$ profile also breaks.
\end{corollary}
\begin{proof}
Suppose \eqref{eq:localcrit} failed at every point. Then
\[
u_0'(x)\ge-\beta_0(m)|u_0(x)|
\qquad\text{for all }x\in\R.
\]
If $u_0(x_*)>0$, then, as long as $u_0$ stays positive to the right of $x_*$,
\[
\frac{\mathrm d}{\mathrm dx}
\left(e^{\beta_0(m)\,x}u_0(x)\right)\ge0.
\]
Integrating gives
\begin{equation}\label{eq:decayrightlower}
u_0(x)\ge u_0(x_*)e^{-\beta_0(m)\,(x-x_*)},
\qquad x\ge x_*.
\end{equation}
A finite first zero $x_1>x_*$ would satisfy
\begin{equation}\label{eq:decayfirstzero}
u_0(x_1)=0.
\end{equation}
By continuity, inequality \eqref{eq:decayrightlower} at $x=x_1$ gives
\begin{equation}\label{eq:decayfirstpositive}
u_0(x_1)\ge u_0(x_*)e^{-\beta_0(m)\,(x_1-x_*)}>0.
\end{equation}
Equality \eqref{eq:decayfirstzero} contradicts inequality \eqref{eq:decayfirstpositive}. Thus \eqref{eq:decayrightlower} holds for every $x\ge x_*$. In particular,
\begin{equation}\label{eq:decayrightlimit}
\liminf_{x\to+\infty}e^{\beta_0(m)\,x}u_0(x)
\ge u_0(x_*)e^{\beta_0(m)\,x_*}>0.
\end{equation}
Inequality \eqref{eq:decayrightlimit} contradicts assumption \eqref{eq:rapiddecay}, which requires the same weighted profile to tend to zero at $+\infty$.

If instead $u_0(x_*)<0$, consider $-u_0(x_*-r)$ for $r\ge0$. Its derivative is $u_0'(x_*-r)$, so the same argument gives
\begin{equation}\label{eq:decayleftlower}
-u_0(x_*-r)\ge -u_0(x_*)e^{-\beta_0(m)\,r}>0
\qquad(r\ge0).
\end{equation}
Inequality \eqref{eq:decayleftlower} implies
\begin{equation}\label{eq:decayleftlimit}
\liminf_{r\to\infty}e^{\beta_0(m)\,r}[-u_0(x_*-r)]
\ge-u_0(x_*)>0.
\end{equation}
Inequality \eqref{eq:decayleftlimit} contradicts assumption \eqref{eq:rapiddecay}, which requires the weighted profile in \eqref{eq:decayleftlimit} to tend to zero as $r\to\infty$. A nonzero continuous profile has either a positive or a negative value, so failure of \eqref{eq:localcrit} everywhere is impossible. Theorem~\ref{thm:local} applies.

For $m=1$, the nonzero-profile hypothesis gives
\begin{equation}\label{eq:decaynonzero}
u_0\not\equiv0.
\end{equation}
If the profile had no negative derivative, it would be nondecreasing. Since an $H^s$ profile tends to zero at both infinities, monotonicity would imply
\begin{equation}\label{eq:decayidenticallyzero}
u_0(x)=0\qquad\text{for every }x\in\R.
\end{equation}
Conclusion \eqref{eq:decayidenticallyzero} contradicts hypothesis \eqref{eq:decaynonzero}. Every nonzero profile therefore has a point of negative derivative, and the Burgers case of Theorem~\ref{thm:amp} applies.
\end{proof}

\section{Odd symmetry and mixed thresholds}
The symmetry criteria below hold for the parameter ranges stated in their theorems. The mixed criterion is emphasized for $m>4$, beyond the range of the single-point theorem.

\subsection{A negative central slope}
\begin{theorem}[Wave breaking criterion III]\label{thm:oddnegative}
Let $m\ge1$ and $u_0(x)\in H^s(\mathbb{R})$ with $s>\frac{3}{2}$. Suppose $u_0$ is odd about $x_0$:
\[ u_0(x_0+r)=-u_0(x_0-r),\qquad r\in\R.
\]
If $u_0'(x_0)<0$, then the solution to problem (\ref{eq:pde}) undergoes wave breaking, and
\begin{equation}\label{eq:oddtime}
\T\le\frac1{-u_0'(x_0)}.
\end{equation}
\end{theorem}
\begin{proof}
Reflection about $x_0$, combined with multiplication by $-1$, preserves the equation: if $u(t,x)$ solves \eqref{eq:nonlocal}, then $-u(t,2x_0-x)$ solves it as well. To check the nonlocal term, the square is reflected without a sign change, the even kernel $p$ preserves that reflection, and its spatial derivative changes sign. The time derivative and the product $uu_x$ change sign in the same way. In formulas,
\[
\begin{aligned}
\partial_t[-u(t,2x_0-x)]&=-u_t(t,2x_0-x),\\
\partial_x[-u(t,2x_0-x)]&=u_x(t,2x_0-x),\\
\partial_x\bigl(p*[-u(t,2x_0-\cdot)]^2\bigr)(x)&=-P_x(t,2x_0-x).
\end{aligned}
\]
Substitution proves that $-u(t,2x_0-x)$ satisfies the same nonlocal equation in the local strong solution class. Because the initial profile is odd, these two solutions have the same initial data. Uniqueness therefore gives
\[
u(t,x_0+r)=-u(t,x_0-r),\qquad u(t,x_0)=0.
\]
The pressure is even about $x_0$ as well, since it is the convolution of the even kernel $p$ with the even function $u^2$. In particular $P_x(t,x_0)=0$, consistently with the persistence of $u(t,x_0)=0$. The constant path $x_0$ consequently solves the characteristic equation with initial position $x_0$, so $q(t,x_0)=x_0$.

Evaluate the slope identity \eqref{eq:char} on the stationary characteristic. Its local amplitude term vanishes, and
\begin{equation}\label{eq:central}
\frac{\mathrm d}{\mathrm dt}u_x(t,x_0)
=-u_x^2(t,x_0)-\frac{m-1}{2}P(t,x_0)
\le-u_x^2(t,x_0).
\end{equation}
Here $P\ge0$ and $m\ge1$ are used. The central slope is nonincreasing and starts strictly negative, so it stays negative. We may divide by its square to obtain
\[
\frac{\mathrm d}{\mathrm dt}\frac1{-u_x(t,x_0)}
=\frac{\frac{\mathrm d}{\mathrm dt}u_x(t,x_0)}{u_x^2(t,x_0)}
\le-1.
\]
Integrating gives
\begin{equation}\label{eq:oddreciprocal}
0<\frac1{-u_x(t,x_0)}\le\frac1{-u_0'(x_0)}-t.
\end{equation}
If $\T>1/[-u_0'(x_0)]$, evaluating \eqref{eq:oddreciprocal} at $t=1/[-u_0'(x_0)]$ gives the zero upper bound
\begin{equation}\label{eq:oddcomparison-zero}
\frac1{-u_0'(x_0)}-\frac1{-u_0'(x_0)}=0.
\end{equation}
Equality \eqref{eq:oddcomparison-zero} contradicts inequality \eqref{eq:oddreciprocal} at that time, because the reciprocal in \eqref{eq:oddreciprocal} must be strictly positive and at most zero. Thus the solution cannot exist beyond this finite time, and its maximal existence time satisfies $\T<\infty$. Hence \eqref{eq:oddtime} holds, and Lemma~\ref{prop:breaking} proves wave breaking.
\end{proof}

\begin{remark}\emph{[Role of odd symmetry]
Oddness is a condition on the entire initial profile, rather than on its value at one point. It keeps the center fixed and removes the local term $\frac{m-1}{2}u^2$ from the central slope equation for all times of strong existence. Merely assuming $u_0(x_0)=0$ would not give that conclusion: the characteristic value could subsequently become nonzero. Once the slope is negative, positivity of $P$ can only accelerate its decrease for $m\ge1$.\\
For $1\le m\le4$, the hypothesis is also covered by Theorem~\ref{thm:local}, because oddness gives $u_0(x_0)=0$. The independent central-characteristic proof explains why the same bound remains valid for every $m>4$. It is also the comparison argument used after the waiting interval in Theorem~\ref{thm:oddpositive}. The bound is an upper estimate for the first breakdown time of the whole solution; another characteristic may break earlier.}
\end{remark}

\subsection{A mixed pointwise-value and amplitude criterion}
\begin{theorem}[Wave breaking criterion IV]\label{thm:mixed}
Let $m>4$ and $u_0(x)\in H^s(\mathbb{R})$ with $s>\frac{3}{2}$, and define
\begin{equation}\label{eq:cmix}
c_3(m)=\frac{m-1+\sqrt{(m-1)^2+32(m-3)}}8.
\end{equation}
If some $x_0\in\R$ satisfies
\begin{equation}\label{eq:mixedcrit}
-u_0'(x_0)>\abs{u_0(x_0)}+c_3(m)\norm{u_0}_{L^\infty},
\end{equation}
then the solution to problem (\ref{eq:pde}) undergoes wave breaking, with
\begin{equation}\label{eq:mixedtime}
\begin{aligned}
\T\le\frac4{(m-1)\norm{u_0}_{L^\infty}}
\left(1-\exp\left\{-\frac{m-1}
{4[(-u_0'(x_0)-|u_0(x_0)|)/\norm{u_0}_{L^\infty}-c_3(m)]}\right\}\right)\\
<\frac4{(m-1)\norm{u_0}_{L^\infty}}.
\end{aligned}
\end{equation}
\end{theorem}
\begin{proof}
The strict hypothesis implies $\norm{u_0}_{L^\infty}>0$. Work along the characteristic starting at $x_0$, before both $\T$ and $4/((m-1)\norm{u_0}_{L^\infty})$. At a time when the characteristic value of $u$ is nonzero, differentiating the absolute value and using \eqref{eq:char} gives
\[
\begin{aligned}
&\frac{\mathrm d}{\mathrm dt}
[-u_x(t,q(t,x_0))-|u(t,q(t,x_0))|]\\
&\quad=u_x^2(t,q(t,x_0))-\frac{m-1}{2}u^2(t,q(t,x_0))\\
&\qquad\quad+\frac{m-1}{2}
[P(t,q(t,x_0))+\sgn(u(t,q(t,x_0)))P_x(t,q(t,x_0))]\\
&\quad\ge u_x^2(t,q(t,x_0))-\frac{m-1}{2}u^2(t,q(t,x_0)).
\end{aligned}
\]
The last inequality uses $P\ge|P_x|$. At a zero of the characteristic value, the right derivative of $|u|$ equals $\frac{m-1}{2}|P_x|$, so the same lower bound follows from $P-|P_x|\ge0$. The expression being differentiated is locally Lipschitz, and the inequality holds almost everywhere.

To spell out the square expansion, at every time where the preceding derivative exists,
\[
\begin{aligned}
&u_x^2(t,q(t,x_0))-\frac{m-1}{2}|u(t,q(t,x_0))|^2\\
&\quad=[-u_x(t,q(t,x_0))-|u(t,q(t,x_0))|]^2\\
&\qquad\quad+2[-u_x(t,q(t,x_0))-|u(t,q(t,x_0))|]|u(t,q(t,x_0))|\\
&\qquad\quad-\frac{m-3}{2}|u(t,q(t,x_0))|^2.
\end{aligned}
\]
As long as $-u_x(t,q(t,x_0))-|u(t,q(t,x_0))|\ge0$, the cross term is nonnegative. Dropping it and then using the amplitude envelope gives
\begin{equation}\label{eq:mixedric}
\begin{aligned}
&\frac{\mathrm d}{\mathrm dt}
[-u_x(t,q(t,x_0))-|u(t,q(t,x_0))|]\\
&\quad\ge[-u_x(t,q(t,x_0))-|u(t,q(t,x_0))|]^2
-\frac{m-3}{2}|u(t,q(t,x_0))|^2\\
&\quad\ge[-u_x(t,q(t,x_0))-|u(t,q(t,x_0))|]^2
-\frac{(m-3)\norm{u_0}_{L^\infty}^2}{2(1-\frac{m-1}{4}\norm{u_0}_{L^\infty}t)^2}.
\end{aligned}
\end{equation}
For clarity, the coefficient $\frac{m-3}{2}$ comes from
$\frac{m-1}{2}-1$; the final inequality is \eqref{eq:envelope}.

The threshold constant satisfies
\[
c_3^2(m)-\frac{m-1}{4}c_3(m)-\frac{m-3}{2}=0,
\qquad 2c_3(m)-\frac{m-1}{4}>0.
\]
Apply the product rule directly to the left-hand expression below, using \eqref{eq:mixedric} and these two identities. Whenever the expression in square brackets is positive, the resulting inequality is
\begin{equation}\label{eq:mixedgap}
\begin{aligned}
&\frac{\mathrm d}{\mathrm dt}
\left[\frac{(1-\frac{m-1}{4}\norm{u_0}_{L^\infty}t)
[-u_x(t,q(t,x_0))-|u(t,q(t,x_0))|]}{\norm{u_0}_{L^\infty}}-c_3(m)\right]\\
&\quad\ge\frac{\norm{u_0}_{L^\infty}}{1-\frac{m-1}{4}\norm{u_0}_{L^\infty}t}
\left[\frac{(1-\frac{m-1}{4}\norm{u_0}_{L^\infty}t)
[-u_x(t,q(t,x_0))-|u(t,q(t,x_0))|]}{\norm{u_0}_{L^\infty}}-c_3(m)\right]^2.
\end{aligned}
\end{equation}
In obtaining \eqref{eq:mixedgap}, we have discarded the product of the same positive square-bracket expression with
$\frac{\norm{u_0}_{L^\infty}}{1-\frac{m-1}{4}\norm{u_0}_{L^\infty}t}(2c_3(m)-\frac{m-1}{4})$.
The initial value of that expression is positive by \eqref{eq:mixedcrit}. To justify that the prerequisite sign persists, start on the interval where the bracket is positive, which is nonempty by continuity. Since $c_3(m)>0$ and the envelope factor is positive, positivity of the bracket implies $-u_x(t,q(t,x_0))-|u(t,q(t,x_0))|>0$. Thus \eqref{eq:mixedric} applies on that interval. Inequality \eqref{eq:mixedgap}, integrated there, makes the bracket at least its strictly positive initial value. If the bracket had a first zero before $\min\{\T,4/((m-1)\norm{u_0}_{L^\infty})\}$, integration up to that time and continuity would give
\begin{equation}\label{eq:mixedfirstpositive}
\begin{aligned}
&\frac{(1-\frac{m-1}{4}\norm{u_0}_{L^\infty}t)
[-u_x(t,q(t,x_0))-|u(t,q(t,x_0))|]}{\norm{u_0}_{L^\infty}}-c_3(m)\\
&\quad\ge\frac{-u_0'(x_0)-|u_0(x_0)|}{\norm{u_0}_{L^\infty}}-c_3(m)>0,
\end{aligned}
\end{equation}
contradicting the assumed zero. Hence the required sign and \eqref{eq:mixedgap} hold on the whole interval under consideration.

Divide \eqref{eq:mixedgap} by the square of its positive bracket, reverse the sign, and integrate. The result is
\begin{equation}\label{eq:mixedreciprocal} \begin{aligned}
0<&\frac1{\displaystyle
\frac{(1-\frac{m-1}{4}\norm{u_0}_{L^\infty}t)
[-u_x(t,q(t,x_0))-|u(t,q(t,x_0))|]}{\norm{u_0}_{L^\infty}}-c_3(m)}\\
\le&\frac1{(-u_0'(x_0)-|u_0(x_0)|)/\norm{u_0}_{L^\infty}-c_3(m)}
+\frac4{m-1}\log\left(1-\frac{m-1}{4}\norm{u_0}_{L^\infty}t\right).
\end{aligned}
\end{equation}
The integration uses
\[
\int_0^t\frac{\norm{u_0}_{L^\infty}}{1-\frac{m-1}{4}\norm{u_0}_{L^\infty}r}\dd r
=-\frac4{m-1}\log\left(1-\frac{m-1}{4}\norm{u_0}_{L^\infty}t\right).
\]
The strict hypothesis implies that the time on the right-hand side of \eqref{eq:mixedtime} lies strictly between zero and $4/((m-1)\norm{u_0}_{L^\infty})$. At that time, the final upper bound in \eqref{eq:mixedreciprocal} becomes
\begin{equation}\label{eq:mixedcomparison-zero}
\begin{aligned}
&\frac1{(-u_0'(x_0)-|u_0(x_0)|)/\norm{u_0}_{L^\infty}-c_3(m)}\\
&\quad+\frac4{m-1}\log\left(\exp\left\{-\frac{m-1}
{4[(-u_0'(x_0)-|u_0(x_0)|)/\norm{u_0}_{L^\infty}-c_3(m)]}\right\}\right)=0.
\end{aligned}
\end{equation}
If the solution existed beyond that time, equality \eqref{eq:mixedcomparison-zero} would contradict inequality \eqref{eq:mixedreciprocal}: the reciprocal in \eqref{eq:mixedreciprocal} would be strictly positive and at most zero. Thus the solution cannot exist beyond the finite time displayed in \eqref{eq:mixedtime}, so $\T<\infty$. Therefore \eqref{eq:mixedtime} holds, and Lemma~\ref{prop:breaking} gives wave breaking.
\end{proof}

\begin{remark}
\emph{The displayed proof only requires $m>3$: the assumption makes $\frac{m-3}{2}$ positive and gives a positive root in \eqref{eq:cmix}. Hence the same formula and conclusion extend to $m>3$. The range $m>4$ is emphasized because it lies beyond the single-point criterion. For $3<m\le4$, Theorem~\ref{thm:local} gives a weaker sufficient hypothesis: its threshold is at most $|u_0(x_0)|$, whereas the mixed criterion adds the positive quantity $c_3(m)\norm{u_0}_{L^\infty}$. Consequently the extension is valid but adds no new initial profiles in that overlapping range.\\
For $m>4$, the mixed criterion and the amplitude criterion must be compared at the same point. The term $|u_0(x_0)|$ can offset the reduction from $c_1$ to $c_3$; the exact condition for a smaller threshold is derived in Section~6. No assertion of uniform improvement is intended.}
\end{remark}

\subsection{Zero and small positive central slopes}
\begin{theorem}[Wave breaking criterion V]\label{thm:oddpositive}
Let $m>1$ and $u_0(x)\in H^s(\mathbb{R})$ with $s>\frac{3}{2}$. Suppose that $u_0\not\equiv0$ is odd about $x_0$. Define the initial convolution value and threshold by
\[ P_0=(p*u_0^2)(x_0)>0,\qquad
\Theta_m(u_0)=\frac{3(m-1)P_0^2}{32(3m+1)\norm{u_0}_{L^\infty}^3}.
\]
If
\begin{equation}\label{eq:positivecrit}
u_0'(x_0)<\Theta_m(u_0),
\end{equation}
then the solution to problem (\ref{eq:pde}) undergoes wave breaking. In particular, zero central slope is permitted. The lifespan satisfies
\begin{equation}\label{eq:positivetime}
\T\le\frac{3P_0}{8(3m+1)\norm{u_0}_{L^\infty}^3}
+\frac1{\displaystyle\frac{3(m-1)P_0^2}{32(3m+1)\norm{u_0}_{L^\infty}^3}-u_0'(x_0)}.
\end{equation}
\end{theorem}
\begin{proof}
Because $u_0$ is nonzero and $p$ is strictly positive, $\norm{u_0}_{L^\infty}>0$ and $P_0>0$. Also $P_0\le \norm{u_0}_{L^\infty}^2$ because $\int_\R p=1$. Odd symmetry is preserved by the argument in Theorem~\ref{thm:oddnegative}, and the central slope obeys \eqref{eq:central}. We shall first show that $P(t,x_0)$ stays sufficiently positive for an explicit short interval. The positive forcing drives the central slope below zero, after which the reciprocal-slope argument applies. The argument distinguishes whether the solution exists beyond the endpoint of the interval \eqref{eq:tau}, since evaluation at that endpoint is legitimate only in that case.

Differentiate $P=p*u^2$ in time. Substituting \eqref{eq:nonlocal} gives
\[
P_t=2p*(uu_t)
=-2p*(u^2u_x)-(m-1)p*(uP_x).
\]
Since $u^2u_x=\frac13\partial_x(u^3)$, differentiation of the convolution gives
\begin{equation}\label{eq:ptidentity}
P_t=-\frac23p_x*u^3-(m-1)p*(uP_x).
\end{equation}
Now $\norm p_1=\norm{p_x}_1=1$. Apply the convolution bound
$\norm{f*g}_\infty\le\norm f_1\norm g_\infty$
to both terms and use \eqref{eq:half}. We obtain
\begin{equation}\label{eq:pt}
\begin{aligned}
\norm{P_t(t)}_\infty
&\le\frac23\norm{u(t)}_\infty^3
+(m-1)\norm{u(t)}_\infty\norm{P_x(t)}_\infty\\
&\le\left(\frac23+\frac{m-1}{2}\right)\norm{u(t)}_\infty^3
=\frac{3m+1}{6}\norm{u(t)}_\infty^3.
\end{aligned}
\end{equation}
These identities require no extra differentiability of the strong solution. Indeed, $u_t\in C(H^{s-1})\subset C(L^2)$ and $u\in C(L^2\cap L^\infty)$ on compact time intervals. The identity $\partial_t(u^2)=2uu_t$ is therefore valid in $L^1$. Convolution with the bounded kernel $p$ permits differentiation in time. Finally $u^3\in W^{1,1}$, so integration by parts transfers its spatial derivative to $p_x$ and proves \eqref{eq:ptidentity}. The same regularity also justifies integrating \eqref{eq:pt} in time below.

Consider times
\begin{equation}\label{eq:tau}
0\le t\le\frac{3P_0}{8(3m+1)\norm{u_0}_{L^\infty}^3}
\end{equation}
for which the solution exists. On the comparison interval,
\[
\frac{m-1}{4}\norm{u_0}_{L^\infty}t
\le\frac{3(m-1)P_0}{32(3m+1)\norm{u_0}_{L^\infty}^2}
\le\frac{3(m-1)}{32(3m+1)}<\frac1{32}.
\]
Thus every time in \eqref{eq:tau} satisfies $t<4/((m-1)\norm{u_0}_{L^\infty})$, so the denominator in \eqref{eq:envelope} remains positive. Estimate \eqref{eq:envelope} gives
\[
\norm{u(t)}_\infty\le\frac{32}{31}\norm{u_0}_{L^\infty}<2\norm{u_0}_{L^\infty}.
\]
Using the simpler upper bound $2\norm{u_0}_{L^\infty}$ in \eqref{eq:pt}, then integrating in time, yields
\[
\begin{aligned}
|P(t,x_0)-P_0|
&\le\int_0^t\norm{P_t(r)}_\infty\dd r\\
&\le\frac{3m+1}{6}(2\norm{u_0}_{L^\infty})^3t\\
&\le\frac{3m+1}{6}\,8\norm{u_0}_{L^\infty}^3
\frac{3P_0}{8(3m+1)\norm{u_0}_{L^\infty}^3}
=\frac{P_0}{2}.
\end{aligned}
\]
Therefore $P(t,x_0)\ge P_0/2$ throughout \eqref{eq:tau} whenever the solution is defined there.

If $\T\le3P_0/[8(3m+1)\norm{u_0}_{L^\infty}^3]$, the bound \eqref{eq:positivetime} already follows, since its second term is positive. Otherwise the solution exists throughout that interval. Discard the nonpositive term $-u_x^2(t,x_0)$ in \eqref{eq:central} and use $P(t,x_0)\ge P_0/2$ to get
\[
\frac{\mathrm d}{\mathrm dt}u_x(t,x_0)\le-\frac{m-1}{4}P_0.
\]
Integrating to the endpoint of \eqref{eq:tau} gives
\[ \begin{aligned}
u_x\left(\frac{3P_0}{8(3m+1)\norm{u_0}_{L^\infty}^3},x_0\right)
&\le u_0'(x_0)-\frac{m-1}{4}P_0
\frac{3P_0}{8(3m+1)\norm{u_0}_{L^\infty}^3}\\
&=u_0'(x_0)-\frac{3(m-1)P_0^2}{32(3m+1)\norm{u_0}_{L^\infty}^3}<0.
\end{aligned}
\]
The strict sign is exactly the assumption \eqref{eq:positivecrit}. After the endpoint of \eqref{eq:tau}, the central slope remains negative, by \eqref{eq:central}, and
\[
\frac{\mathrm d}{\mathrm dt}\frac1{-u_x(t,x_0)}
=\frac{\frac{\mathrm d}{\mathrm dt}u_x(t,x_0)}{u_x^2(t,x_0)}\le-1.
\]
No lower bound on $P$ after that endpoint is needed; its nonnegativity suffices.

Integrating once more, now from the endpoint of \eqref{eq:tau}, gives
\begin{equation}\label{eq:positivereciprocal}
\begin{aligned}
0<\frac1{-u_x(t,x_0)}
\le{}&\frac1{\displaystyle\frac{3(m-1)P_0^2}{32(3m+1)\norm{u_0}_{L^\infty}^3}-u_0'(x_0)}\\
&-\left(t-\frac{3P_0}{8(3m+1)\norm{u_0}_{L^\infty}^3}\right).
\end{aligned}
\end{equation}
Suppose the solution existed beyond the time on the right-hand side of \eqref{eq:positivetime}. Evaluating \eqref{eq:positivereciprocal} at that time gives the upper bound
\begin{equation}\label{eq:positivecomparison-zero}
\begin{aligned}
&\frac1{\displaystyle\frac{3(m-1)P_0^2}{32(3m+1)\norm{u_0}_{L^\infty}^3}-u_0'(x_0)}\\
&\quad-\frac1{\displaystyle\frac{3(m-1)P_0^2}{32(3m+1)\norm{u_0}_{L^\infty}^3}-u_0'(x_0)}=0.
\end{aligned}
\end{equation}
Equality \eqref{eq:positivecomparison-zero} contradicts inequality \eqref{eq:positivereciprocal} at that time, because the reciprocal in \eqref{eq:positivereciprocal} must be strictly positive and at most zero. Thus the solution cannot persist beyond this finite upper bound, and its maximal existence time satisfies $\T<\infty$. Hence \eqref{eq:positivetime} holds. Lemma~\ref{prop:breaking} proves that the resulting finite-time breakdown is wave breaking.
\end{proof}

\begin{remark}\emph{[What drives the slope transition]
At the odd center the value $u(t,x_0)$ vanishes, so the positive local term in the slope equation is absent. The term $-\frac{m-1}{2}P(t,x_0)$ is negative and can turn a nonnegative initial central slope into a negative one. The threshold $\Theta_m(u_0)$ is an explicit sufficient allowance, not an optimal one. Because it uses $P_0$ and $\norm{u_0}_{L^\infty}$, the condition is a nonlocal initial-data criterion even though the slope is evaluated at the center.\\
The first term in \eqref{eq:positivetime} is a waiting time during which a definite fraction of the initial nonlocal forcing persists. The second term is the reciprocal of the guaranteed negative slope after that wait. If breaking occurs during the waiting interval, the bound already holds. If the initial slope is negative, Theorem~\ref{thm:oddnegative} also gives the bound $1/[-u_0'(x_0)]$ without a waiting interval; either bound may be smaller. The present criterion additionally allows zero and small positive slopes.\\
Strict inequality in \eqref{eq:positivecrit} is essential to the particular estimate: it leaves a positive denominator in the second term. Equality gives no conclusion by the argument. Finally, multiplying a profile by a positive number $a$ multiplies $P_0$ by $a^2$ and $\Theta_m$ by $a$. The slope hypothesis therefore has the same amplitude scaling as the equation, while both terms in the lifespan bound scale as $a^{-1}$.}
\end{remark}

\section{Quantitative comparisons and examples}
\subsection{Comparisons among the present thresholds}
For $m\ne1$, both the linear term and the square-root term below increase when $|m-1|/4$ is replaced by $|m-1|/2$. Thus the two explicit formulas give
\[ \begin{aligned}
c_1(m)
&=\frac12\left(\frac{|m-1|}{4}
+\sqrt{\frac{(m-1)^2}{16}+2|m-1|}\right)\\
&<\frac12\left(\frac{|m-1|}{2}
+\sqrt{\frac{(m-1)^2}{4}+2|m-1|}\right)
=c_2(m).
\end{aligned}
\]
When $1<m\le4$, the defining quadratic for $c_1(m)$ gives
\[
c_1^2(m)=\frac{m-1}{4}c_1(m)+\frac{m-1}{2}
>\frac{m-1}{2}>\frac{m-1}{3}.
\]
Consequently $c_1(m)>\sqrt{(m-1)/3}\ge\beta_0(m)$. Since $|u_0(x_0)|\le \norm{u_0}_{L^\infty}$, Criterion~I implies Criterion~II at the same point. Criterion~II has a weaker sufficient hypothesis than the amplitude wave breaking criterion and uses less initial information. The comparison concerns only the displayed criteria.

For $m>4$, formulas \eqref{eq:cenv} and \eqref{eq:cmix} directly give
\[
c_1(m)=\frac{m-1+\sqrt{(m-1)^2+32(m-1)}}8
>\frac{m-1+\sqrt{(m-1)^2+32(m-3)}}8=c_3(m).
\]
At a fixed observation point, subtract the mixed threshold from the amplitude threshold and divide by $\norm{u_0}_{L^\infty}>0$. The mixed threshold is smaller exactly when
\[ \frac{|u_0(x_0)|}{\norm{u_0}_{L^\infty}}<c_1(m)-c_3(m).
\]
In particular, it is smaller at a zero of $u_0$. It need not be smaller at every point, because it also contains $|u_0(x_0)|$.

For example, substituting $m=5$ gives
\[ c_2(5)=1+\sqrt3\approx2.732,\qquad
c_1(5)=2,\qquad c_3(5)=\frac{1+\sqrt5}{2}\approx1.618.
\]
The mixed threshold is smaller precisely when
\[
\frac{|u_0(x_0)|}{\norm{u_0}_{L^\infty}}<\frac{3-\sqrt5}{2}\approx0.382.
\]
The two wave breaking criteria here concern the same equation, profile, and observation point.

\subsection{Concrete comparisons with published results}
\paragraph{The CH single-point criterion.}
Brandolese \cite[Theorem 2.1, CH specialization]{B14} proves breaking if
\[ u_0'(x_0)<-\abs{u_0(x_0)}
\]
for the CH equation
\[
u_t-u_{txx}+3uu_x=2u_xu_{xx}+uu_{xxx}.
\]
Theorem~\ref{thm:local} has the same local information requirement, but applies to \eqref{eq:pde} with coefficient $\beta_0(m)$. At $m=4$ the coefficient equals $1$; the numerical agreement does not make the DP statement a corollary of a CH theorem. In CH the nonlocal pressure contains a $u_x^2$ term. The present proof instead bounds a one-sided convolution of $u^2$ using the spatial supremum in \eqref{eq:z}. The convolution estimate gives the structural difference in the estimates.

\paragraph{Periodic DP and the domain issue.}
Brandolese \cite[Proposition 1.3]{BL16} gives, for periodic DP with dispersive parameter $\kappa$, the sufficient condition
\[ v_0'(x_0)<-\sqrt{\frac32}\abs{v_0(x_0)+\kappa}.
\]
For dispersionless DP, our real-line criterion at $m=4$ has coefficient $1$, rather than $\sqrt{3/2}$. The comparison concerns coefficients and information requirements across different domains, not a strict inclusion of the periodic theorem. The periodic Liouville theorem in \cite{BL16} also yields breaking of every nontrivial periodic odd profile, irrespective of its central slope. Consequently, admitting small positive central slopes is not a new periodic phenomenon. The present contribution in that direction is the quantitative real-line forcing estimate for every $m>1$.

\paragraph{The generalized-DP results in Li et al.~\cite{LML26} and Xiao et al.~\cite{XZL24}}
Li et al.~\cite{LML26} report a conservation law, amplitude boundedness obtained through transport estimates, and Lyapunov-function breaking criteria on both $\R$ and the circle, subject to coefficient restrictions. Xiao et al.~\cite{XZL24} likewise report a conservation law, amplitude boundedness, and local-in-space breaking criteria on both domains under coefficient restrictions. Comparing with the simple local-in-space blow -up criterion obtained in this paper, however, the main results in \cite{LML26,XZL24} do not contain the local-in-space wave breaking criterion of the case $m=4$ for the standard Degasperis-Procesi equation.

\paragraph{A conservation-free amplitude benchmark and Zhao--Yan.}
Zhao and Yan \cite{ZY25} consider classical DP on $\R$, which is exactly \eqref{eq:pde} at $m=4$, for strong solutions with $u_0\in H^s(\R)$, $s>3/2$. For comparison, the elementary bound $\norm{P_x}_\infty\le\norm{u}_\infty^2$ yields, with $A=\norm{u_0}_{L^\infty}>0$,
\begin{equation}\label{eq:zyenvelope}
\norm{u(t)}_\infty\le\frac{A}{1-\frac32At},
\qquad 0\le t<\min\{\T,2/(3A)\}.
\end{equation}
For the same equation, domain and regularity class, \eqref{eq:envelope} gives instead
\[
\norm{u(t)}_\infty\le\frac{A}{1-\frac34At},
\qquad 0\le t<\min\{\T,4/(3A)\}.
\]
Thus the coefficient in the amplitude differential inequality is halved. The envelope is strictly smaller for every positive time in the common validity interval, and its denominator vanishes at $4/(3A)$ rather than $2/(3A)$. Both estimates are obtained without conservation laws. The improvement comes from \eqref{eq:half}, which retains the cancellation between the two nonnegative one-sided integrals.

\paragraph{A recent damped-DP benchmark.}
For the dissipative and dispersive DP equation, Escher, Li and Wei
\cite[Theorem 4.1]{ELW25} give the sufficient threshold
\[
u_0'(x_0)<-\frac{\lambda+\sqrt{\lambda^2+4\mu^2}}2,
\]
where $\lambda>0$ is the damping parameter and $\mu$ is their explicit norm-dependent constant. Their nonlocal equation contains
$-\lambda u-\partial_xp*(3u^2/2+2ku)$.

\subsection{Smooth profiles illustrating the hypotheses}
For any $m>0$, consider
\[ u_0(x)=-Ax e^{-kx^2},\qquad A,k>0.
\]
Then $-u_0'(0)=A$ and $\norm{u_0}_{L^\infty}=A/\sqrt{2ke}$. Criterion~I holds whenever $\sqrt{2ke}>c_1(m)$. The calculation demonstrates how spatial concentration can satisfy an amplitude wave breaking criterion even when the amplitude scale $A$ is arbitrary. The example is analytic, not a numerical experiment.

For a zero central slope, take
\[ u_0(x)=x^3e^{-x^2}.
\]
The function is a nonzero odd Schwartz profile, with $u_0'(0)=0$,
\[
\norm{u_0}_{L^\infty}=(3/2)^{3/2}e^{-3/2},\qquad
P_0=\int_0^\infty e^{-r}r^6e^{-2r^2}\dd r>0.
\]
Theorem~\ref{thm:oddpositive} proves breaking for every $m>1$. The example is not covered by the negative-central-slope assumption at the center, although another criterion may apply at another point.

For a small positive central slope, let
\[ u_{0,\eta}(x)=(x^3+\eta x)e^{-x^2},\qquad\eta>0.
\]
Its central derivative equals $\eta$. The amplitude $\norm{u_{0,\eta}}_{L^\infty}$ and convolution $P_0(\eta)$ are continuous in $\eta$, and $\Theta_m(u_{0,0})>0$ for each fixed $m>1$. Hence $\eta<\Theta_m(u_{0,\eta})$ for all sufficiently small positive $\eta$. The family explicitly exhibits the class of profiles permitted by the forcing criterion. It does not establish that every odd profile with arbitrarily large positive central slope breaks under that criterion.

\section{Conclusion}
We established five sufficient wave-breaking criteria with explicit lifespan bounds for \eqref{eq:pde}. Characteristic identities and Riccati comparisons yield the thresholds without conservation laws; the positive quadratic invariant \eqref{eq:energy} supplies the finite-interval amplitude bound \eqref{eq:linear}, ensuring that finite-time breakdown consists of bounded amplitude and unbounded negative slope. The results distinguish parameter coverage, initial information and symmetry assumptions.

Set $A=\norm{u_0}_{L^\infty}>0$, $v_0=|u_0(x_0)|$ and $d_0=-u_0'(x_0)$.

\noindent\textbf{(I) General amplitude criterion.}
For every $m>0$, Theorem~\ref{thm:amp} gives wave breaking when $d_0>c_1(m)A$, with $c_1(m)$ defined in \eqref{eq:cenv}. For $m\ne1$, the sharpened one-sided convolution estimate reduces the benchmark threshold and yields \eqref{eq:amptime}. This is the only criterion covering $0<m<1$; at $m=1$, it reduces to the Burgers condition $d_0>0$ and $\T\le1/d_0$.

\noindent\textbf{(II) Single-point criterion.}
For $1\le m\le4$, Theorem~\ref{thm:local} requires only $d_0>\beta v_0$, where $\beta=\beta_0(m)$, and gives $\T\le(d_0-\beta v_0)^{-1}$. No global norm or symmetry is needed. At $m=4$, this becomes $u_0'(x_0)<-|u_0(x_0)|$ for DP on the line, providing a norm-free real-line condition. 

\noindent\textbf{(III) Negative slope under odd symmetry.}
For data odd about $x_0$ and every $m\ge1$, Theorem~\ref{thm:oddnegative} requires only $d_0>0$ and gives $\T\le1/d_0$. Preserved oddness fixes the central characteristic and removes its local amplitude term. This overlaps Criterion~II for $1\le m\le4$ and extends the symmetry conclusion to $m>4$.

\noindent\textbf{(IV) Mixed criterion.}
For $m>4$, Theorem~\ref{thm:mixed} requires $d_0>v_0+c_3(m)A$ and gives \eqref{eq:mixedtime}. It improves Criterion~I precisely when $v_0/A<c_1(m)-c_3(m)$, hence near suitable zeros rather than uniformly. Its extension to $3<m\le4$ is valid but weaker than Criterion~II.

\noindent\textbf{(V) Nonlocal forcing under odd symmetry.}
For nonzero odd data and $m>1$, Theorem~\ref{thm:oddpositive} requires $u_0'(x_0)<\Theta_m(u_0)$, where $P_0=(p*u_0^2)(x_0)>0$ and $\Theta_m(u_0)=3(m-1)P_0^2/[32(3m+1)A^3]$. Persistence of the nonlocal forcing drives the central slope negative, allowing zero or sufficiently small positive initial slope. The bound \eqref{eq:positivetime} combines an explicit waiting time with a reciprocal-slope estimate.

The criteria overlap: Criterion~I implies Criterion~II on their common range, while Criterion~V extends Criterion~III for $m>1$ using additional nonlocal information. Criteria~I, II and IV require no symmetry. The smallest applicable lifespan bound may be used. These refinements build on earlier conservation and symmetry mechanisms. The sufficient conditions do not classify global solutions; sharp thresholds, localization of the first singularity and continuation beyond breaking remain open.

\section*{Acknowledgements}
This paper was supported by the National Natural Science Foundation of China (Grant 12301599).

\end{document}